\documentclass[11pt]{article}
\usepackage[dvips]{graphics}
\usepackage{amsthm,amsfonts,amsmath, amssymb, mathrsfs}
\usepackage{alltt,makeidx,enumerate}
\usepackage{epsfig}
\usepackage{subfig}
\usepackage{pdflscape}
\usepackage{color}
\allowdisplaybreaks

\newtheorem{lem}{Lemma}[section]
\newtheorem{thm}[lem]{Theorem}

\newtheorem{example}[lem]{Example}

\theoremstyle{definition}
\newtheorem{rem}[lem]{Remark}

\newenvironment{prueba}{\noindent\textit{Proof}:}{  \qed\\\indent}

\newcommand{\me}{\mathrm{e}}

\newcommand{\dif}{\mathrm{d}}

\newcommand{\Div}{\mathrm{Div\,}}
\newcommand{\tr}{\mathrm{trace\,}}

\newcommand{\Adj}{\mathrm{adj\,}}

\newcommand{\limite}[2]{\lim_{#1\rightarrow #2}}
\newcommand{\deru}[1]{#1^\prime}
\newcommand{\derd}[1]{#1^{\prime\prime}}

\newcommand{\norm}[1]{\left\Vert#1\right\Vert}
\newcommand{\abs}[1]{\left\vert#1\right\vert}
\newcommand{\set}[1]{\left\{#1\right\}}
\newcommand{\mc}[1]{\mathcal{#1}}
\newcommand{\Real}{\mathbb R}
\newcommand{\eps}{\varepsilon}
\newcommand{\To}{\rightarrow}

\newcommand{\B}{\mathcal{B}}
\newcommand{\ts}[1]{\mathbf{#1}}
\newcommand{\tsg}[1]{\boldsymbol{#1}}

\newcommand{\pd}[2]{\frac{\partial#1}{\partial#2}}
\newcommand{\td}[2]{\frac{\dif#1}{\dif#2}}

\begin{document}
\title{Instabilities of compressible rotating disks}

\author{Pablo V. Negr\'on--Marrero\\
Department of Mathematics\\
   University of Puerto Rico\\
   Humacao, Puerto Rico 00791\and
  Errol Montes--Pizarro\\
  Department of Mathematics and Physics\\
  University of Puerto Rico \\
  Cayey, Puerto Rico}

\maketitle
\tableofcontents

\begin{abstract}
In their pioneer work, Rabier and Ogden (1987) studied the occurrence of  
instabilities for steady states of rotating cylinders composed of an 
incompressible material. Specifically, they showed that for some value 
$\omega^*$ of the angular velocity parameter, the linearized boundary value 
problem for such steady states possess eigenvalues accumulating at the value 
$\omega^*$. At this value $\omega^*$, the complementing condition for the 
linearized problem fails, a condition related to the existence of Rayleigh 
waves of certain types. Moreover there is a value $\omega_c>\omega^*$ for which 
the original boundary value problem looses ellipticity for angular velocities 
$\omega>\omega_c$. In this paper we study the corresponding problem for rotating 
disks in the case of compressible materials. Contrary to the
incompressible case, the trivial branch of solutions (purely radial
expansions) can not be determined explicitly for compressible
materials. For a general class of compressible materials we characterize the 
values of the angular velocity parameter $\omega$ for which the complementing 
condition for the linearized boundary value problem fails and those for which 
ellipticity is lost. We give convergence results on the so 
called incompressible limit for a family of Hadamard--Green type
compressible materials together with some numerical examples.
\end{abstract}

\section{Introduction}
The problem of computing the deformed configuration of a rotating
cylinder has been study extensively in the engineering community mostly for
incompressible materials (Neo--Hookean type). Perhaps one of the most important
works in this respect is the one by Rabier and Oden \cite{RaOg1987} for
in--plane steady state deformations of a cylinder made of an incompressible
material. (See also \cite{OdLi1986} and \cite{GoPoWi2013} for numerical 
treatments of this problem as well as contact problems for viscoelastic 
materials.) For in--plane deformations the problem reduces to one of a rotating
two dimensional annular disk. In this case the equations of
elasticity, subject to the incompressiblity constraint and an interior
Dirichlet type boundary condition, have the identity deformation (plus some
pressure function) as a solution, which we call the \textit{trivial solution}.
Using this solution they showed that for some value $\omega^*$ of the rotation
parameter $\omega$, the linearized (about the trivial solution) boundary value
problem for such steady states, possess (nonlinear) eigenvalues accumulating at
$\omega^*$.
Moreover there is a value $\omega_c>\omega^*$ for which the original boundary
value problem looses ellipticity for rotations $\omega>\omega_c$.

In this paper we study the corresponding problem for rotating disks in the case
of compressible materials, We study the problem both from a variational point of
view and from a local bifurcation analysis perspective as well. In the
variational case we posed the problem as one of minimizing the action
potential\footnote{Actually the functional we consider is the (negative) of the
action potential, which we henceforth keep referring to as the action
potential.} over an appropriate subset of functions in a certain Sobolev space.
We employ a rather general class of nonlinear stored energy functions which
together with the requirement of positive determinant for the deformation
gradient, renders the use of the direct method of the calculus of variations a
nontrivial one. Still, using the techniques developed in \cite{MuSp}, we are
able to show in Section \ref{CVn} that minimizers for the action
functional
exist for \textit{Hadamard--Green} type stored energy functions and for
values of the rotational
parameter $\omega$ for which strong ellipticity of the underline operator
holds. This leads to the Euler--Lagrange equations for
these minimizers as given by the (nonlinear) boundary value problem
\eqref{EL-cart} and justified by Theorem \ref{EL_proof}.

Contrary to the
incompressible case, the trivial branch of
solutions (purely radial expansions) can not be determined explicitly for
compressible materials. Thus we prove as well in Section \ref{CVr} an existence
theorem for radial solutions as minimizers of the action potential restricted
to radial deformations. These radial minimizers also satisfy the corresponding
radial Euler--Lagrange equations (cf. \eqref{triv_bvp}). In Section \ref{Lin} we
study the linearization of the boundary value problem \eqref{EL-cart} about the
trivial solution. Using this we get necessary conditions (cf.
\eqref{SE_triv_sol}) for the linearized operator to be strongly elliptic. For
Hadamard--Green type materials we show that these necessary conditions
are actually sufficient.

The complementing condition (CC) for a linear boundary value problem is a
compatibility condition between the principal part of a differential operator
and the corresponding principal part of the boundary operators. Failure of the
complementing condition for problems in continuum mechanics have been
associated with instabilities like wrinkling in materials. The results in
\cite{HeMo2003}, \cite{SSunp}, \cite{NeMaMoPi01}, and \cite{RaOg1987} also
suggest that in the context of elasticity there is a recurrent relation between
violation of the CC and the existence of sequences of possible bifurcation
points accumulating at a point where the CC fails. The results on strong
ellipticity from Section \ref{Lin} are then used in Section \ref{CC} to give
a characterization of failure of the CC for our problem. As the trivial
solution is not known explicitly in our problem, this condition depends
(implicitly) on the rotation parameter $\omega$ through the ``unknown'' trivial
deformation.

In Section \ref{LBif} we define the differential operators and spaces
necessary for a local bifurcation analysis of our problem using the techniques
developed in \cite{HeSi98}, \cite{He2003}, \cite{HeMo2003}. Our operators
satisfy most of the conditions for such an analysis, namely, ellipticity, CC,
and the Fredholm property. However, as the trivial solution is not known
explicitly in our problem, we are not able to check the existence of (nonlinear)
eigenvalues and eigenfunctions, even for specific materials. Notwithstanding, we
show in Section \ref{IncL} that for a family of Hadamard--Green type
compressible materials in the so called \textit{incompressible limit}, the
corresponding minimizers converge to a minimizer of the incompressible problem
treated in \cite{RaOg1987}. Thus we expect that for compressible materials
``close'' to an incompressible one, the corresponding compressible problems have
the eigenvalues and eigenfunctions needed for a local analysis, and that local
bifurcation of non trivial solutions, as predicted by Theorem \ref{GBT}, should
take place.

In Section \ref{Num_results} we discuss briefly the numerical schemes for
computing solutions of the boundary value problem \eqref{triv_bvp} (trivial
solutions) and for the minimization of the action potential. Using the
numerically computed trivial solutions for specific stored
energy functions, we determine graphically the values $\omega^*$ at which the
CC fails and how $\omega^*$ varies as the parameter $p$ in the stored energy
function (cf. \eqref{SEp}) changes. Also we show numerically that in the
incompressible limit, the values of $\omega^*$ at which the complementing
condition for the compressible problems fail, converge to the corresponding
value reported in \cite{RaOg1987} for the incompressible case. In addition we
give a particular example of an approximate nontrivial minimizer of the action
potential.

\section{Problem formulation}
We consider a body occupying the region
\begin{equation}\label{body}
 \Omega=\set{\ts{x}\in\Real^2\,:\,a<\norm{\ts{x}}<1},
\end{equation}
for given $0<a<1$. We write $\partial\Omega=\Gamma_d\cup\Gamma_f$ where
\begin{equation}\label{boundary}
\Gamma_d=\set{\ts{x}\in\Real^2\,:\,\norm{\ts{x}}=a},\quad
\Gamma_f=\set{\ts{x}\in\Real^2\,:\,\norm{\ts{x}}=1}.
\end{equation}
Let $(R,\Theta)$ be polar coordinates over $\Omega$ so that
\[
 \ts{x}=(x,y)=R(\cos(\Theta)\,\ts{i}+\sin(\Theta)\,\ts{j}) =R\,\ts{E}_1(\Theta),
\]
where
\[
 \ts{E}_1(\Theta)=\cos(\Theta)\,\ts{i}+\sin(\Theta)\,\ts{j},\quad
  \ts{E}_2(\Theta)=-\sin(\Theta)\,\ts{i}+\cos(\Theta)\,\ts{j}
\]
For functions $u(R,\Theta)$ and $v(R,\Theta)$ that are $2\pi$ periodic in 
$\Theta$, and $\omega\ge0$, we define a deformation of $\Omega$ by
\begin{equation}\label{steady_def}
 \ts{p}(\ts{x},t)=u(R,\Theta+\omega t)\,\ts{i}+v(R,\Theta+\omega t)\,\ts{j},
\end{equation}
where
\[
 R=\sqrt{x^2+y^2},\quad\Theta=\tan^{-1}\left(\frac{y}{x}\right).
\]
Note that the deformation $\ts{p}$ represents a \textit{steady state or motion}
of the body (cf. \cite{RaOg1987}).

For a (non--linearly) elastic isotropic material we have that the stored energy
function $W(\ts{F})$ (energy per unit volume) is given by
\begin{equation}\label{Wisot}
W(\ts{F})=\sigma\left(\ts{F}:\ts{F},\det\ts{F}\right),
\end{equation}
for some function $\sigma(\cdot,\cdot)$ and
$\ts{A}:\ts{B}=\tr(\ts{A}\ts{B}^T)$ is the inner product of the second 
order tensors 
$\ts{A}$ and $\ts{B}$. The \textit{first 
Piola-Kirchhoff} stress tensor and \textit{elasticity} tensor are respectively 
given by
\begin{eqnarray}
 \ts{S}(\ts{F})&=&\td{W}{\ts{F}}(\ts{F})=2\sigma_{,1}\ts{F}+\sigma_{,2}
 \left(\Adj\ts{F}\right)^T,\label{PK1st}\\
\mc{A}(\ts{F})[\ts{H}]&=&2\sigma_{,1}\ts{H}+2(2\sigma_{,11}(\ts{H}:\ts{F})+
\sigma_{,12}(\ts{H}:(\Adj\ts{F})^t))\ts{F}\nonumber\\
&&+\sigma_{,2}(\Adj\ts{H})^t+(2\sigma_{,21}(\ts{H}:\ts{F})+
\sigma_{,22}(\ts{H}:(\Adj\ts{F})^t))(\Adj\ts{F})^t,\label{etensor}
\end{eqnarray}
where the partial derivatives of $\sigma$ are evaluated at 
$(\ts{F}:\ts{F},\det\ts{F})$.

Note that
\[
 \ts{p}_t(\ts{x},t)=\omega\left(u_\Theta(R,\Theta+\omega t)\,\ts{i}
+v_\Theta(R,\Theta+\omega t)\,\ts{j}\right).
\]
We set $\ts{u}(\ts{x})=\ts{p}(\ts{x},0)$. Using the periodicity in $\Theta$ of
$u$ and $v$, one can check that
\begin{eqnarray*}
 \int_{\Omega}W(\nabla\ts{p}(\ts{x},t))\,\dif\ts{x} 
&=&\int_{\Omega}W(\nabla\ts{u}(\ts{x}))\,\dif\ts{x},\\
\int_{\Omega}\norm{\ts{p}_t(\ts{x},t)}^2\,\dif\ts{x}
&=&\omega^2\int_{\Omega}\norm{\ts{u}_\Theta(\ts{x})}^2\,\dif\ts{x}.
\end{eqnarray*}
Thus the functional (potential minus kinetic energy), which is the negative of
the \textit{action integral} due the deformation $\ts{u}$, is given (up to a
constant) by
\begin{equation}\label{funct1}
 E(\ts{u})=\int_{\Omega}W(\nabla\ts{u}(\ts{x}))\,\dif\ts{x} -\frac{1}{2}
 \rho_0\omega^2\int_{\Omega}\norm{\ts{u}_\Theta(\ts{x})}^2\,\dif\ts{x},
\end{equation}
where $\rho_0$ is the material density (assumed to be constant). Note that the
deformation $\ts{u}(\ts{x})$ can be characterized by
\begin{eqnarray*}
 \ts{u}(\ts{x})&=&u(R,\Theta)\,\ts{i}+v(R,\Theta)\,\ts{j},\quad\mbox{(polar
coordinates on $\Omega$)},\\
 &=&f(\ts{x})\,\ts{i}+g(\ts{x})\,\ts{j},\quad\mbox{(carrtessian coordinates
on $\Omega$)},
\end{eqnarray*}
where $\ts{x}=(x,y)$. The function pairs $(u,v)$ and $(f,g)$ are related by
\[
 u(R,\Theta)=f(R\cos\Theta,R\sin\Theta),\quad
 v(R,\Theta)=g(R\cos\Theta,R\sin\Theta),
\]
from which we get that
\[
 u_\Theta=-yf_x+xf_y,\quad v_\Theta=-yg_x+xg_y.
\]
Thus setting $\ts{t}=(-y,x)$, we can write \eqref{funct1} as
\begin{eqnarray}
 E(\ts{u})&=&\int_{\Omega}W(\nabla\ts{u}(\ts{x}))\,\dif\ts{x}-\frac{1}{2}
 \rho_0\omega^2\int_{\Omega}\norm{(\nabla\ts{u})\ts{t}}^2\,\dif\ts{x},
 \nonumber\\
 &=& E_{\mbox{mec}}(\ts{u})-\frac{1}{2}\rho_0\omega^2
 \int_{\Omega}\norm{(\nabla\ts{u})\ts{t}}^2\,\dif\ts{x},\label{functC}
\end{eqnarray}
where
\begin{equation}\label{functmec}
 E_{\mbox{mec}}(\ts{u})=\int_{\Omega}W(\nabla\ts{u}(\ts{x}))\,\dif\ts{x}.
\end{equation}

We assume that
the deformation $\ts{u}$ satisfies the boundary condition
\[
 \left.\ts{u}(\ts{x})\right|_{\Gamma_d}=\frac{A}{a}\,\ts{x},
\]
for some constant $A\in(0,1)$. Note that the term $(\nabla\ts{u})\ts{t}$ 
represents a \textit{tangential derivative} and is a consequence or follows 
from assumption \eqref{steady_def}. 

For a smooth $\ts{v}$ which vanishes on
$\Gamma_d$, we formally have that
\begin{eqnarray*}
 \left.\td{}{\eps}E(\ts{u}+\eps\ts{v})\right|_{\eps=0}&=& 
\int_{\Omega}\ts{S}(\nabla\ts{u}(\ts{x})):\nabla\ts{v}(\ts{x})\,\dif\ts{x}-
 \rho_0\omega^2\int_{\Omega}(\nabla\ts{u})\ts{t}\cdot(\nabla\ts{v})\ts{t}\,
 \dif\ts{x}\\
&=&\int_{\Omega}\left[-\Div\ts{S}(\nabla\ts{u}(\ts{x}))+\rho_0\omega^2
\nabla((\nabla\ts{u})\ts{t})\ts{t}\right]\cdot\ts{v}(\ts{x})
\,\dif\ts{x}+\\
&&\int_{\Gamma_f}
[\ts{S}(\nabla\ts{u}(\ts{x}))\ts{n}]\cdot\ts{v}(\ts{x})\,\dif
s,
\end{eqnarray*}
where $\ts{n}$ is the outer normal to the boundary of $\Omega$, and we used 
that (see Appendix \ref{appd})
\[
 \int_{\Omega}(\nabla\ts{u})\ts{t}\cdot(\nabla\ts{v})\ts{t}\,\dif\ts{x}=
 -\int_{\Omega}(\nabla((\nabla\ts{u})\ts{t})\ts{t})\cdot\ts{v}(\ts{x})
\,\dif\ts{x}.
\]
Thus formally, for a minimiser $\ts{u}$ of $E(\cdot)$, we must have
\begin{subequations}\label{EL-cart}
 \begin{eqnarray}
&\Div\ts{S}(\nabla\ts{u}(\ts{x}))=\rho_0\omega^2\,
\nabla((\nabla\ts{u})\ts{t})\ts{t},
\quad\ts{x}\in\Omega,\label{ELpdef}&\\
&\left.\ts{u}\right|_{\Gamma_d}=\frac{A}{a}\,\ts{x},\quad
\left.\ts{S}(\nabla\ts{u}(\ts{x}))\ts{n}\right|_{\Gamma_f}=\ts{0}.\label{ELbcf}&
 \end{eqnarray}
\end{subequations}

\section{A variational formulation}\label{CVn}
We now study the problem from the previous section from a variational point 
of view. As a model mechanical stored energy function, we shall consider the 
function\footnote{However our results hold for more general stored energy 
functions under suitable growth conditions.}:
\begin{equation}\label{SEp}
 W(\ts{F})=\frac{\kappa}{p}\norm{\ts{F}}^p+h(\det\ts{F}),
\end{equation}
where $\norm{\ts{F}}=\sqrt{\ts{F}:\ts{F}}$. For this stored energy function, 
the 
function $\sigma$ in \eqref{Wisot} is given by:
\begin{equation}\label{sig-SEp}
 \sigma(a,b)=\frac{\kappa}{p}\,a^{\frac{p}{2}}+h(b).
\end{equation}
We assume that the function 
$h\,:\,(0,\infty)\To(0,\infty)$ is strictly convex and such that
\begin{equation}\label{hgrowth}
 \limite{d}{0^+}h(d)=\infty,\quad\limite{d}{\infty}\frac{h(d)}{d}=\infty.
\end{equation}
The case $p=2$ in \eqref{SEp} is called that of a 
\textit{Hadamard--Green} material while the case $p=2$ with 
$h(d)=\frac{1}{m}d^{-m}$ is called a \textit{Blatz--Ko} type material.
For the stored energy function \eqref{SEp} we have that:
\[
\ts{S}(\ts{F})=\kappa\norm{\ts{F}}^{p-2}\ts{F}+\deru{h}(\det\ts{F})(\Adj\ts{F}
)^T.
\]
\subsection{Existence of minimizers}
We look for minimizers of \eqref{functC} over the set of \textit{admissible}
deformations
\begin{equation}\label{admset}
 \mc{F}=\Big\{\ts{u}\in W^{1,p}(\Omega)\,:\,
\det\nabla\ts{u}>0\mbox{ a.e.},\,
\ts{u}\mbox{ satisfies INV condition},\,\left.\ts{u}\right|_{\Gamma_d}=
\frac{A}{a}\,\ts{x}\Big\},
\end{equation}
with $p\ge2$. Note that as $p\ge2$, then $\det\nabla\ts{u}\in L^1(\Omega)$. 
\begin{rem}
INV denotes the condition, relating to the invertibility of mappings $\ts{u}\in 
W^{1,p}(\Omega)$, introduced in \cite[Definition 3.2]{MuSp}. It can be 
thought in our two dimensional case of as the requirement that (almost) every 
circle centered at any point in $\Omega$, is a solid, impenetrable
1--dimensional body that is subjected to a continuous deformation. Thus, all 
matter that was originally inside such a circle must remain inside and all 
matter that was originally outside such a circle must remain outside.
\end{rem}

The following lemma provides us with a Poincar\'e--type inequality for 
functions in $\mc{F}$.
\begin{lem}\label{Poincare-Fried-ineq}
For $p\ge2$, let $\ts{u}\in
W^{1,p}(\Omega)$ satisfy $\ts{u}=\frac{A}{a}\,\ts{x}$ over $\Gamma_d$. Then
there exists a constant $C>0$ independent of $\ts{u}$ such that
\[
 \int_{\Omega}\norm{\ts{u}}^p\,\dif\ts{x}\le C\left(
\int_{\Omega}\norm{\nabla\ts{u}}^p\,\dif\ts{x}+1\right).
\]
\end{lem}
\begin{prueba}
 Let $\Omega'=\set{\ts{\ts{x}}\in\Real^2\,:\,\norm{\ts{x}}<1}$. We now extend
$\ts{u}$ to $\Omega'$ by setting
\[
\tilde{\ts{u}}(\ts{x})=\left\{\begin{array}{rcl}
\ts{u}(\ts{x})&,&\ts{x}\in\Omega,\\
\frac{A}{a}\,\ts{x}&,&\norm{\ts{x}}\le a.
\end{array}\right.
\]
It follows now that $\tilde{\ts{u}}\in W^{1,p}(\Omega')$. Moreover, the function
$\ts{v}(\ts{x})=\tilde{\ts{u}}(\ts{x})-\frac{A}{a}\,\ts{x}$ for
$\ts{x}\in\Omega'$, vanishes in $\set{\ts{x}\in\Real^2\,:\,\norm{\ts{x}}\le a}$.
It follows now from \cite[Theorem 2.3]{ZhQi2005} that
\[
 \int_{\Omega'}\norm{\ts{v}}^p\,\dif\ts{x}\le C
 \int_{\Omega'}\norm{\nabla\ts{v}}^p\,\dif\ts{x}.
\]
But
\[
 \int_{\Omega'}\norm{\nabla\ts{v}}^p\,\dif\ts{x}=
 \int_{\Omega}\norm{\nabla\ts{u}}^p\,\dif\ts{x},
\]
and
\[
 \int_{\Omega'}\norm{\tilde{\ts{u}}}^p\,\dif\ts{x}-
 \int_{\Omega'}\norm{\frac{A}{a}\,\ts{x}}^p\,\dif\ts{x}\le
 \int_{\Omega'}\norm{\ts{v}}^p\,\dif\ts{x}.
\]
Hence
\[
 \int_{\Omega'}\norm{\tilde{\ts{u}}}^p\,\dif\ts{x}\le C
 \int_{\Omega}\norm{\nabla\ts{v}}^p\,\dif\ts{x}+
 \int_{\Omega'}\norm{\frac{A}{a}\,\ts{x}}^p\,\dif\ts{x}.
\]
The result now follows upon redefining $C$ and using that
\[
 \int_{\Omega}\norm{\ts{u}}^p\,\dif\ts{x}\le
 \int_{\Omega'}\norm{\tilde{\ts{u}}}^p\,\dif\ts{x}.
\]
\end{prueba}

We now give conditions for the functional \eqref{functC} to be bounded below.
\begin{lem}\label{Elowbnd}
 Let the stored energy function $W$ be given by \eqref{SEp}. Then the
functional $E(\cdot)$ over $\mc{F}$ is bounded below
for any  fixed $\omega$ when $p>2$, and for $\rho_0\omega^2<\kappa$ when $p=2$.
 \end{lem}
 \begin{prueba}
 It follows from \cite[Lemma 3.3]{SiSp2010} that
 \[
\norm{\nabla\ts{u}}\ge\frac{1}{R}\norm{(\nabla\ts{u})\ts{t}}\ge
\norm{(\nabla\ts{u})\ts{t}},
 \]
where $R^2=x^2+y^2$. It follows now from \eqref{functC} and \eqref{SEp} that
\begin{equation}\label{lbnd1}
E(\ts{u})\ge\int_{\Omega}\left[\frac{\kappa}{p}\norm{(\nabla\ts{u})\ts{t}}
^p-\frac{1}{2}\rho_0 \omega^2\norm{(\nabla\ts{u})\ts{t}}^2\right]\dif\ts{x}.
\end{equation}
For $p>2$ the result follows now since the function $x\mapsto\frac{\kappa}{p}
x^{p}-\frac{1}{2}\rho_0\omega^2x^2$ is bounded below over $[0,\infty)$.
For $p=2$, the above inequality yields that
\begin{equation}\label{lbnd2}
E(\ts{u})\ge\int_{\Omega}\left[\frac{1}{2}(\kappa-\rho_0 
\omega^2)\norm{(\nabla\ts{u})\ts{t}}^2\right]\dif\ts{x},
\end{equation}
which is nonnegative if $\rho_0\omega^2<\kappa$.
\end{prueba}
Using this result we can prove the existence of minimizers for $E(\cdot)$
over $\mc{F}$ for the case $p=2$.
\begin{thm}\label{exist_min}
 Assume a stored energy function of the form \eqref{SEp} with $p=2$, and that
\eqref{hgrowth} holds. Then there exists $\ts{u}^*\in\mc{F}$
such that
\[
 E(\ts{u}^*)=\inf_{\ts{u}\in\mc{F}}E(\ts{u}),
\]
provided $\rho_0\omega^2<\kappa$.
\end{thm}
\begin{prueba}
 It follows from Lemma \ref{Elowbnd} that
$\ell=\inf_{\ts{u}\in\mc{F}}E(\ts{u})\in\Real$. Hence there exists an infimizing
sequence $\set{\ts{u}_j}$ such that $E(\ts{u}_j)\To\ell$ as $j\To\infty$. From 
the inequality \eqref{lbnd2} and the boundedness of the sequence 
$\set{E(\ts{u}_j)}$, we get that the sequence $\set{K_j}$ with
\[
 K_j=\int_{\Omega}\norm{(\nabla\ts{u}_j)\ts{t}}^2\,\dif\ts{x},
\]
must be bounded. From the boundedness of $\set{K_j}$ and that of
$\set{E(\ts{u}_j)}$, it follows that the mechanical energies
\[
E_{\mbox{mec}}(\ts{u}_j)=\int_{\Omega}W(\nabla\ts{u}_j(\ts{x}))\,\dif\ts{x},
\]
are bounded as well. Hence it follows from \eqref{SEp} that the sequence 
$\set{\nabla\ts{u}_j}$ is bounded in $L^2(\Omega)$. Using this and Lemma 
\ref{Poincare-Fried-ineq}, we get that $\set{\ts{u}_j}$ is bounded 
in $L^2(\Omega)$ as well, and that $\set{\ts{u}_j}$ is bounded 
in $W^{1,2}(\Omega)$. Thus it has a subsequence (not 
relabelled) converging weakly in $W^{1,2}(\Omega)$ to some
$\ts{u}^*$. Since $(\ts{u}_j)\in\mc{F}$, it follows that $\ts{u}^*$ 
satisfies the INV condition. As $\ts{u}_j-\frac{A}{a}\ts{x}\in 
W^{1,p}_0(\Omega)$ we have that 
$\ts{u}^*-\frac{A}{a}\ts{x}\in W^{1,p}_0(\Omega)$. Thus $\ts{u}^*$ 
satisfies the boundary condition on $\Gamma_d$ a.e.

From from the second condition in \eqref{hgrowth} and De La Vall\'ee--Poussin
criteria, we get that the sequence of determinants $\set{\det\nabla\ts{u}_j}$
has a subsequence (not relabelled) converging weakly in $L^1(\Omega)$ to some
function $\alpha$. From \eqref{hgrowth} and the boundedness of the mechanical 
energies, we get that $\alpha>0$ a.e. in $\Omega$. Using now 
\cite[Lemma 3.2]{SiSp2000}, we get that $\alpha=\det\nabla\ts{u}^*$. 
Combining this with the results in the previous paragraph we get that 
$\ts{u}^*\in\mc{F}$.

For the stored energy function \eqref{SEp}, our functional is given by
\[
 E(\ts{u})=\int_{\Omega}\left[\frac{\kappa}{2}\norm{\nabla\ts{u}}^2
 +h(\det\nabla\ts{u})-\frac{1}{2}
 \rho_0\omega^2\norm{(\nabla\ts{u})\ts{t}}^2\right]\,\dif\ts{x}.
\]
Since (see \cite[Lemma 3.3]{SiSp2010})
\[
 \norm{\nabla\ts{u}}^2=\frac{1}{R^2}\left[\norm{(\nabla\ts{u})\ts{x}}^2+
 \norm{(\nabla\ts{u})\ts{t}}^2\right],
\]
where $\ts{x}=(x,y)$, we have that $E(\cdot)$ above can be written as
\[
 E(\ts{u})=\int_{\Omega}\left[\frac{\kappa}{2R^2}\norm{(\nabla\ts{u})\ts{x}}^2+
 \frac{1}{2}(\frac{\kappa}{R^2}-\rho_0\omega^2)\norm{(\nabla\ts{u})\ts{t}}^2
 +h(\det\nabla\ts{u})\right]\,\dif\ts{x},
\]
which is weakly lower semi--continuous provided $\rho_0\omega^2<\kappa$. Hence
\[
 E(\ts{u}^*)\le\liminf_jE(\ts{u}_j),
\]
which implies that $\ts{u}^*$ is a minimizer of $E(\cdot)$ over
$\mc{F}$.
\end{prueba}
\begin{rem}
 For the case $p>2$ the above proof goes almost the same up to the point of the 
weak lower semi--continuity of the functional $E(\cdot)$ which we have not been 
able to establish.
\end{rem}

\subsection{The Euler--Lagrange equations}
In this section we give conditions on the stored energy function $W$ that
guarantees that the minimizers in Theorem \ref{exist_min} satisfy a certain weak 
form of the
Euler--Lagrange equations. If in addition we assume that these minimizers are
$C^2$, then they satisfy the classical Euler--Lagrange equations
\eqref{EL-cart}.
     We assume that for some positive constants $K$ and $\eps_0$, the stored
energy function $W(\cdot)$ satisfy the following:
\begin{equation}\label{Wgrowth}
 \abs{\td{W}{\ts{F}}(\ts{G}\ts{F})\ts{F}^T}\le K[W(\ts{F})+1],\quad\forall
\ts{F}\in M_+^{2\times2},
\end{equation}
whenever $\abs{\ts{G}-\ts{I}}<\eps_0$. We refer to \cite{Ba2002} for a
discussion of \eqref{Wgrowth} and other related constitutive hypotheses.
\begin{thm}\label{EL_proof}
 Assume that $\ts{u}^*$ is a minimizer over $\mc{F}$ of $E(\cdot)$ as given by
\eqref{functC}, and that the stored energy function $W(\cdot)$
satisfy \eqref{Wgrowth}. Then
\begin{equation}\label{ELCwform}
\int_{\Omega}\left[\td{W}{\ts{F}}(\nabla\ts{u}^*)-
\rho_0\omega^2((\nabla\ts{u}^*)\ts{t})\otimes\ts{t}\right]
:\nabla[\ts{v}(\ts{u}^*)]\,\dif\ts{x}=0,
\end{equation}
for all $\ts{v}\in C^1(\Real^2)$ with $\ts{v}=\ts{0}$ on $\ts{u}^*(\Gamma_d)$.
Moreover if $\ts{u}^*\in C^2(\Omega)\cap C^1(\bar{\Omega})$ with
$\det\nabla\ts{u}^*>0$ in $\Omega$, then \eqref{EL-cart} hold.
\end{thm}
\begin{prueba}
We use variations of $\ts{u}^*$ of the form
$\ts{u}_s=\ts{u}^*+s\ts{v}(\ts{u}^*)$ where $\ts{v}\in C^1(\Real^2)$ with
$\ts{v}=\ts{0}$ on $\ts{u}^*(\Gamma_d)$. Clearly $\ts{u}_s$ satisfy the
boundary condition on $\Gamma_d$, $\det\nabla\ts{u}_s>0$ a.e. for $s$
sufficiently small, and from \cite[Corollary 6.4]{SiSp2000} it follows that
$\ts{u}_s$ satisfies INV for $s$ small enough. Hence $\ts{u}_s\in\mc{F}$ for
$s$ sufficiently small. Now
\[
\int_{\Omega}[W(\nabla\ts{u}_s)-W(\nabla\ts{u}^*)]\dif\ts{x}
=s\int_{\Omega}\!\left[\int_0^1\td{W}{\ts{F}}([\ts{I}+st\nabla\ts{v}(\ts{
u}^*)]\nabla\ts{u}^*)(\nabla\ts{u}^*)^T\,\dif
t\right]:\nabla\ts{v}(\ts{u}^*)\dif\ts{x}
\]
It follows now from \eqref{Wgrowth} that for $s$ small enough,
\[
\abs{\int_0^1\td{W}{\ts{F}}([\ts{I}+st\nabla\ts{v}(\ts{
u}^*))]\nabla\ts{u}^*)\nabla(\ts{u}^*)^T\,\dif
t}\le K[W(\nabla\ts{u}^*)+1]\in L^1(\Omega).
\]
Upon invoking the Dominated Convergence Theorem, we get that
\begin{equation}\label{aux121}
\limite{s}{0}\dfrac{1}{s}\int_{\Omega}\left[W(\nabla\ts{u}_s)-
W(\nabla\ts{u}
^*)\right]\dif\ts{x}=\int_{\Omega}\td{W}{\ts{F}}(\nabla\ts{u}^*)
:\nabla[\ts{v}(\ts{u}^*)]\, \dif\ts{x}.
\end{equation}
Also
\begin{equation}\label{aux122}
 \limite{s}{0}\dfrac{1}{s}\int_{\Omega}\left[\norm{(\nabla\ts{u}_s)\ts{t}}^2
 -\norm{(\nabla\ts{u}^*)\ts{t}}^2\right]\,\dif\ts{x}=
 2\int_{\Omega}(((\nabla\ts{u}^*)\ts{t})\otimes\ts{t}):\nabla[\ts{v}(\ts{u}^*)]
 \,\dif\ts{x}.
\end{equation}
As $\ts{u}^*$ is a minimizer for $E(\cdot)$ over $\mc{F}$, we must have that
\[
 \limite{s}{0}\dfrac{1}{s}[E(\ts{u}_s)-E(\ts{u}^*)]=0,
\]
which upon using \eqref{aux121} and \eqref{aux122} yields \eqref{ELCwform}.

Assume now that $\ts{u}^*\in C^2(\Omega)\cap C^1(\bar{\Omega})$ with
$\det\nabla\ts{u}^*>0$ in $\Omega$. Using the identity
\begin{eqnarray*}
 \int_{\Omega}(((\nabla\ts{u}^*)\ts{t})\otimes\ts{t}):\nabla[\ts{v}(\ts{u}^*)]
 \,\dif\ts{x}&=&-\int_{\Omega}\Div[((\nabla\ts{u}^*)\ts{t})\otimes\ts{t}]\cdot
\ts{v}(\ts{u}^*)\,\dif\ts{x},\\
&=&-\int_{\Omega}(\nabla((\nabla\ts{u}^*)\ts{t})\ts{t})\cdot
\ts{v}(\ts{u}^*)\,\dif\ts{x},
\end{eqnarray*}
the proof of \eqref{ELpdef} is similar to that in \cite[Theorem 5.1]{SiSp2000}
and thus we omit it. Now multiply \eqref{ELpdef} by $\ts{v}(\ts{u}^*)$ and
integrate by parts using \eqref{ELCwform} to get that
\[
 \int_{\Gamma_f}\ts{v}(\ts{u}^*)\cdot\left[ \td{W}{\ts{F}}(\nabla\ts{u}^*)-
\rho_0\omega^2((\nabla\ts{u}^*)\ts{t})\otimes\ts{t}\right]\ts{n}\,\dif
s(\ts{x})=0,
\]
where $\ts{n}$ is the unit outer normal to $\Gamma_f$ (which is actually
$\ts{x}$). Since $(((\nabla\ts{u}^*)\ts{t})\otimes\ts{t})\cdot\ts{n}=0$, the
above reduces to
\[
 \int_{\Gamma_f}\ts{v}(\ts{u}^*)\cdot
\td{W}{\ts{F}}(\nabla\ts{u}^*)\ts{n}\,\dif s(\ts{x})=0.
\]
The normal $\ts{n}$ to $\Gamma_f$ is mapped by $\ts{u}^*$ to
\[
\tilde{\ts{n}}(\ts{u}^*)=(\det\nabla\ts{u}^*)(\nabla\ts{u}^*)^{-T}
\ts{n}.
\]
Thus upon setting $\ts{y}=\ts{u}^*(\ts{x})$, the previous equation is equivalent
to:
\begin{equation}\label{aux119}
\int_{\ts{u}^*(\Gamma_f)}\ts{v}(\ts{y})\cdot \ts{T}(\ts{y})
\tilde{\ts{n}}(\ts{y})\,\dif s(\ts{y})=0,
\end{equation}
where the Cauchy stress tensor $\ts{T}(\ts{u}^*)$ is given by
\[
\ts{T}(\ts{u}^*)=(\det\nabla\ts{u}^*)^{-1}\td{W}{\ts{F}}(\nabla\ts{u}^*)
(\nabla\ts{u}^*)^T.
\]
From \eqref{aux119} and the arbitrariness of $\ts{v}$, we get that
\[
\ts{T}(\ts{y})\tilde{\ts{n}}(\ts{y})=\ts{0},\quad\forall\,\,
\ts{y}\in\ts{u}^*(\Gamma_f),
\]
which after changing variables back to $\Omega$ yields the second equation in
\eqref{ELbcf}.
\end{prueba}

\subsection{The incompressible limit}\label{IncL}
In engineering applications, incompressible models are commnly used to model
fluids and other materials like rubber. Although these
materials are not strictly incomcompressible the use of incompressible models
is
justified by an analysis of the so called \textit{incpmpressible limit}. We
refer to \cite{Sch1985}, \cite{Sch1986} and the references there in for
further developments on this topic. The results in \cite{Sch1985} are
the most relevant to us as they pertain to the dynamical equations for
nonlinear elasticity. The existence theorem given in that paper is for a domain
occupying the whole space (no boundary conditions) and for displacements
(deformation $\ts{u}$ minus identity) vanishing at infinity in the sense of
trace. The result on existence of solutions for small initial data (initial
velocity and determinant) corresponds in our problem to the existence of
solutions for small $\omega$. Such a result in the present paper is covered
by Theorem \ref{exist_min} and Theorem \ref{exist_min_rad}.

In this section we consider the following variation of \eqref{h_term} in which
$K$ now is a ``large'' positive integer:
\begin{equation}\label{h_term_inc}
h_K(\beta)=K\,(\beta-1)^2+h(\beta),
\end{equation}
where $h(\cdot)$ is as in \eqref{SEp}. Note that $h_K(\cdot)$ is convex
and satisfy \eqref{hgrowth}. We let $E_K(\cdot)$ correspond to the functional
$E(\cdot)$ but using $h_K(\cdot)$, that is
\[
 E_K(\ts{u})=\int_{\Omega}\left[\frac{\kappa}{2}\norm{\nabla\ts{u}}^2
 +h_K(\det\nabla\ts{u})-\frac{1}{2}
 \rho_0\omega^2\norm{(\nabla\ts{u})\ts{t}}^2\right]\,\dif\ts{x}.
\]
Now Theorem \ref{exist_min} still holds for this functional. Thus for any given
$K$, we let $\ts{u}_K$ be the minimizer of $E_K(\cdot)$ over $\mc{F}$ given by
Theorem \ref{exist_min} for the case $p=2$ with $\rho_0\omega^2<\kappa$ and
$a=A$. Formally, as $K$ becomes very large, these minimizers should get close
to a function satisfying the constraint $\det\ts{F}=1$ and minimizing the
corresponding functional in the incompressible case. We now show that this is
the case.
\begin{lem}\label{det_conv}
 As $K\To\infty$, the sequence $(\det\nabla\ts{u}_K)$ converges to one in
$L^2(\Omega)$.
\end{lem}
\begin{prueba}
 Since the function $\ts{u}_h=\ts{x}$ belongs to $\mc{F}$ when $a=A$ (cf.
\eqref{admset}), we have that
\[
 E_K(\ts{u}_K)\le E_K(\ts{u}_h)\equiv \mbox{const},
\]
with the constant independent of $K$. Moreover, working as in the proof of
Lemma \ref{Elowbnd}, we get that
\[
E_K(\ts{u}_K)\ge\int_{\Omega}\left[h_K(\det\nabla\ts{u}_K)+\frac{1}{2}
(\kappa-\rho_0
\omega^2)\norm{(\nabla\ts{u}_K)\ts{t}}^2\right]\dif\ts{x},
\]
which together with \eqref{h_term_inc} and for $\rho_0\omega^2<\kappa$, implies
that
\[
 K\int_{\Omega}(\det\nabla\ts{u}_K-1)^2\,\dif\ts{x}\le \mbox{const},
 \quad\forall K.
\]
Thus as $K\To\infty$ we get that
\[
 \int_{\Omega}(\det\nabla\ts{u}_K-1)^2\,\dif\ts{x}\To0,
\]
i.e. $\det\nabla\ts{u}_K\To1$ in $L^2(\Omega)$.
\end{prueba}
We recall that
\[
E(\ts{u})=\int_{\Omega}\left[\frac{\kappa}{2}\norm{\nabla\ts{u}}^2+h
(\det\nabla\ts{u})-\frac{1}{2}\rho_0\omega^2
\norm{(\nabla\ts{u})\ts{t}}^2\right]\,\dif\ts{x},
\]
for $\ts{u}\in\mc{F}$. Note that
\[
 E_K(\ts{u})=E(\ts{u})+K\int_{\Omega}(\det\nabla\ts{u}_K-1)^2\,\dif\ts{x}.
\]
Let
\[
 \mc{F}_{\mbox{inc}}=\left\{\ts{u}\in W^{1,2}(\Omega)\,:\,
\det\nabla\ts{u}=1\mbox{ a.e.},\,\ts{u}\mbox{ satisfies INV condition},\,
\left.\ts{u}\right|_{\Gamma_d}=\ts{x}\right\}.
\]
By a proof similar to that
of Theorem \ref{exist_min} we obtain that there
exists a $\bar{\ts{u}}\in\mc{F}_{\mbox{inc}}$ such that
\[
 E(\bar{\ts{u}})=\min_{\ts{u}\in\mc{F}_{\mbox{inc}}}E(\ts{u}),
\]

Using the minimality properties of the $(\ts{u}_K)$, we can get the following:
\begin{lem}
 The sequence $(\ts{u}_K)$ has the following properties:
 \begin{enumerate}[i)]
  \item $(E_K(\ts{u}_K))$ is increasing.
  \item $\int_{\Omega}(\det\nabla\ts{u}_K-1)^2\,\dif\ts{x}\ge
\int_{\Omega}(\det\nabla\ts{u}_{K+1}-1)^2\,\dif\ts{x}$ for all $K$.
\item $(E(\ts{u}_K))$ is increasing.
\item $E_K(\ts{u}_K)\le E(\bar{\ts{u}})$ for all $K$.
 \end{enumerate}
\end{lem}
\begin{prueba}
 Property (i) follows from the inequalities:
 \[
  E_{K+1}(\ts{u}_{K+1})\ge E_{K}(\ts{u}_{K+1})\ge E_{K}(\ts{u}_{K}).
 \]
Property (ii) is obtained by adding the inequalities:
\[
 E_{K}(\ts{u}_{K})\le E_{K}(\ts{u}_{K+1}),\quad
 E_{K+1}(\ts{u}_{K+1})\le E_{K+1}(\ts{u}_{K}).
\]
Now
\begin{eqnarray*}
E_K(\ts{u}_{K+1})&=&E(\ts{u}_{K+1})+K\int_{\Omega}
(\det\nabla\ts{u}_{K+1}-1)^2\,\dif\ts{x},\,\,\mbox{and},\\
E_K(\ts{u}_{K})&=&E(\ts{u}_{K})+K\int_{\Omega}
(\det\nabla\ts{u}_{K}-1)^2\,\dif\ts{x}.
\end{eqnarray*}
Since $E_K(\ts{u}_{K+1})\ge E_K(\ts{u}_{K})$, property (iii) follows now using
(ii). Finally, since $E_K(\ts{u})=F(\ts{u})$ for
$\ts{u}\in\mc{F}_{\mbox{inc}}$, we have that
\[
 E_K(\ts{u}_K)\le E_K(\bar{\ts{u}})=E(\bar{\ts{u}}).
\]
\end{prueba}

Now we show that the sequence $(\ts{u}_K)$ converges to a minimizer of
$E(\cdot)$ over $\mc{F}_{\mbox{inc}}$.
\begin{thm}\label{inclim}
 The sequence $(\ts{u}_K)$ has a subsequence (not relabelled) such that
$\ts{u}_K\rightharpoonup\ts{u}^*$ in $W^{1,2}(\Omega)$ where
$\ts{u}^*\in\mc{F}_{\mbox{inc}}$ and
\[
 E(\ts{u}^*)=\min_{\ts{u}\in\mc{F}_{\mbox{inc}}} E(\ts{u}).
\]
\end{thm}
\begin{prueba}
 From the uniform boundedness of $(E_K(\ts{u}_K))$, we get that the sequence
$\set{\ts{u}_K}$ is bounded
in $W^{1,2}(\Omega)$. Thus it has a subsequence (not
relabelled) converging weakly in $W^{1,2}(\Omega)$ to some
$\ts{u}^*$. Since $(\ts{u}_K)\in\mc{F}$, it follows that $\ts{u}^*$
satisfies
the INV condition. As $\ts{u}_K-\ts{x}\in W^{1,2}_0(\Omega)$
we have that
$\ts{u}^*-\ts{x}\in W^{1,2}_0(\Omega)$. Thus $\ts{u}^*$
satisfies the boundary condition on $\Gamma_d$ a.e. Moreover from Lemma
\ref{det_conv} and \cite[Lemma 3.2]{SiSp2000}, we get that
$\det\nabla\ts{u}^*=1$ a.e. Thus $\ts{u}^*\in\mc{F}_{\mbox{inc}}$.

Note that
\[
 E(\ts{u}_K)\le E_K(\ts{u}_K)\le E(\bar{\ts{u}}).
\]
As both sequences $(E(\ts{u}_K))$ and $(E_K(\ts{u}_K))$ are increasing, and
$E(\cdot)$ is weakly lower semi--continuous for $\rho_0\omega^2<\kappa$, we get
that
\[
E(\ts{u}^*)\le\limite{K}{\infty}E(\ts{u}_K)\le\limite{K}{\infty}
E_K(\ts{u}_K)\le E(\bar{\ts{u}}).
\]
As $\ts{u}^*\in\mc{F}_{\mbox{inc}}$ and $\bar{\ts{u}}$ minimizes $E(\cdot)$
over $\mc{F}_{\mbox{inc}}$, we must have that $E(\ts{u}^*)=E(\bar{\ts{u}})$,
i.e. $\ts{u}^*$ minimizes $E(\cdot)$ over $\mc{F}_{\mbox{inc}}$.
\end{prueba}

\section{The indirect method}
In this section we recast the boundary value problem \eqref{EL-cart} as an
operator between suitable Banach spaces, in order to perform a local
bifurcation analysis of non trivial (non radial) solutions. Although we are not
able to
check for the existence of (nonlinear) eigenvalues, the result of Theorem
\ref{inclim}
suggest that such eigenvalues for compressible problems in the incompressible
limit, should be close to the corresponding eigenvalues of the
incompressible problem treated in \cite{RaOg1987}.

\subsection{The trivial solution}\label{CVr}
We look for solutions of \eqref{EL-cart} of the form
\begin{equation}\label{triv_sol}
 \ts{u}(\ts{x})=\dfrac{r(R)}{R}\,\ts{x},
\end{equation}
where $R=\norm{\ts{x}}$ and $r\,:\,[a,1]\To[0,\infty)$ is some function to be 
determined. For this deformation we have
\[
 \nabla\ts{u}(\ts{x})=\deru{r}(R)\,\frac{\ts{x}}{R}\otimes\frac{\ts{x}}{R}+
 \frac{r(R)}{R}\left(\ts{I}-\frac{\ts{x}}{R}\otimes\frac{\ts{x}}{R}\right).
\]
Using this, if we let
\begin{equation}\label{se_triv_sol}
\Psi(v_1,v_2)=\sigma\left(v_1^2+v_2^2,v_1v_2\right),
\end{equation}
then we get that up to a constant multiple, \eqref{functC}
reduces to
\begin{equation}\label{E2d}
 I(r)=\int_a^1\left[\Psi\left(\deru{r}(R),\frac{r(R)}{R}\right)
-\frac{1}{2} \rho_0\omega^2r^2(R)\right]R\dif R.
\end{equation}
We minimize $I(\cdot)$ over the set
\[
\mc{F}_{\mbox{rad}}=\set{r\in W^{1,1}(a,1)\,|\,r(a)=A,\,\deru{r}(R)>0\mbox{
a.e.},\, I_{\mbox{mec}}(r)<\infty},
\]
where
\[
 I_{\mbox{mec}}(r)=\int_a^1\Psi\left(\deru{r}(R),\frac{r(R)}{R}\right)
R\dif R.
\]

The proof of the following result is similar to Lemma \ref{Elowbnd} and thus we
omit it.
\begin{lem}\label{ElowbndRad}
 Let the stored energy function $W$ be given by \eqref{SEp}. Then the
functional $I(\cdot)$ over $\mc{F}_{\mbox{rad}}$ is bounded below
for any  fixed $\omega$ when $p>2$, and for $\rho_0\omega^2<\kappa$ when $p=2$.
\end{lem}

We now have the following result on the existence of minimizers for $I(\cdot)$
over $\mc{F}_{\mbox{rad}}$.
\begin{thm}\label{exist_min_rad}
 Assume a stored energy function of the form \eqref{SEp}, and that
\eqref{hgrowth} holds. Then there exists $r_\omega\in\mc{F}_{\mbox{rad}}$
such that
\[
 I(r_\omega)=\inf_{r\in\mc{F}_{\mbox{rad}}}I(r),
\]
for any  fixed $\omega$ when $p>2$, and for $\rho_0\omega^2<\kappa$ when $p=2$.
\end{thm}
\begin{prueba}
Since $I(\cdot)$ is bounded below over $\mc{F}_{\mbox{rad}}$, there
exists a sequence $(r_j)$ of functions in $\mc{F}_{\mbox{rad}}$, such that
\[
 \inf_{r\in\mc{F}_{\mbox{rad}}}I(r)=\limite{j}{\infty}I(r_j).
\]
From \eqref{SEp} and H\"older's inequality (for the case $p>2$) we get thatthat
\[
 I(r)\ge\left\{\begin{array}{ccl}
\displaystyle C\left(\int_a^1r^2(R)\,R\,\dif R\right)^{\frac{p}{2}}
 -\rho_0\omega^2\int_a^1r^2(R)\,R\,\dif R&,&p>2,\\
\displaystyle \frac{1}{2}(\kappa-\rho_0\omega^2)\int_a^1r^2(R)
 \,R\,\dif R&,&p=2,\end{array}\right.
\]
for some positive constant $C$, from which it follows that the sequence
\[
 \left(\int_a^1r_j^2(R)\,R\,\dif R\right),
\]
must be bounded. This together with the convergence of $(I(r_j))$ imply
that the mechanical energies $(I_{\mbox{mec}}(r_j))$ must be bounded, and from
\eqref{SEp}, that the sequence
\[
 \left(\int_a^1h(\delta_j(R))R\,\dif R\right),
\]
is bounded as well, where $\delta_j(R)=\deru{r_j}(R)\frac{r_j(R)}{R}$.

Let $\rho=R^2$ and $u_j(\rho)=r_j^2(\rho^{1/2})$. It follows now
that
\[
 \dot{u}_j(\rho)=\td{u_j}{\rho}(\rho)=\delta_j(\rho^{1/2}),
\]
and that the sequence
\[
 \left(\int_a^1h(\dot{u}_j(\rho))\,\dif \rho\right),
\]
is bounded. Thus from the growth assumption \eqref{hgrowth} on $h(\cdot)$ and De
La Vall\'ee--Poussin Criterion, we get that for some subsequence $(\dot{u}_j)$,
we have $\dot{u}_j\rightharpoonup w$ in $L^1(a,1)$ for some $w\in L^1(a,1)$,
that $(\dot{u}_j)$ is equi--integrable, and that $w>0$ a.e. Letting
\[
 u(\rho)=A^2+\int_{a^2}^\rho w(s)\,\dif s,
\]
and $r_\omega(R)=u(R^2)^{1/2}$, we get from the equi--integrability of
$(\dot{u}_j)$ that $u_j\To u$ in $C[a,1]$. Thus $r_j\To r_\omega$ in $C[a,1]$.
From these we can conclude $r_j\rightharpoonup r_\omega$ in $W^{1,1}(a,1)$ and
that $\delta_{j}\rightharpoonup\delta_{\lambda}$ in $L^1(a,1)$. By the
weak lower semi--continuity properties of $I_{\mbox{mec}}(\cdot)$, we get that
\begin{equation}\label{Emecbdd}
 I_{\mbox{mec}}(r_\omega)\le \liminf_j I_{\mbox{mec}}(r_j)<\infty.
\end{equation}
This together with the facts that $\deru{r_\omega}(R)\ge0$
a.e., and $r_\omega(a)=A$, show that $r_\omega\in\mc{F}_{\mbox{rad}}$.

Since $r_j\To r_\omega$ in $C[a,1]$, we get that
\[
 \int_0^1r_j^2(R)R\,\dif R\To
\int_0^1r_\omega^2(R)R\,\dif R,\quad\mbox{as }j\To\infty.
\]
Combining this with \eqref{Emecbdd} gives that
\[
 I(r_\omega)\le \liminf_k I(r_j),
\]
i.e., that $r_\omega$ is a minimizer.
\end{prueba}

Since $\ts{x}=(x,y)$ and $\ts{t}=(-y,x)$, we get for \eqref{triv_sol} that
\[
 \nabla\ts{u}(\ts{x})\ts{t}=\frac{r(R)}{R}\,\ts{t},\quad
 \nabla(\nabla\ts{u}(\ts{x})\ts{t})\ts{t}=-\frac{r(R)}{R}\,\ts{x}.
\]
Another calculation shows that
\[
 \ts{S}(\nabla\ts{u}(\ts{x}))=\Psi_{,1}\frac{\ts{x}}{R}\otimes\frac{\ts{x}}{R}
 +\Psi_{,2}\frac{\ts{t}}{R}\otimes\frac{\ts{t}}{R},
\]
and
\[
 \Div\ts{S}(\nabla\ts{u}(\ts{x}))=\frac{1}{R}\left[
\td{\Psi_{,1}}{R}+\frac{1}{R}\left(\Psi_{,1}-
\Psi_{,2}\right)\right]\,\ts{x},
\]
where the $\Psi_{,i}$'s with arguments $(\deru{r}(R),r(R)/R)$, are the partial 
derivatives of \eqref{se_triv_sol}. Using these we get that \eqref{EL-cart}
reduces to
\begin{subequations}\label{triv_bvp}
\begin{eqnarray}
&\displaystyle\td{\Psi_{,1}}{R}+\frac{1}{R}\left(\Psi_{,1}-
\Psi_{,2}\right)=-\rho_0\omega^2r(R),\quad a<R<1,&\label{trivode}\\
&r(a)=A,\quad \Psi_{,1}(\deru{r}(1),r(1))=0.&\label{trivbc}
\end{eqnarray}
\end{subequations}
The techniques in \cite{Ba82} can now be adapted to show that the minimizers in
Theorem \ref{exist_min_rad} indeed satisfy the Euler--Lagrange equations
\eqref{triv_bvp}.

Henceforth we shall call
\begin{equation}\label{triv_sol2}
 \ts{u}_\omega(\ts{x})=\dfrac{r_\omega(R)}{R}\,\ts{x},
\end{equation}
the \textit{trivial solution} of \eqref{EL-cart}. Note
that contrary to the case in \cite{RaOg1987}, the function $\ts{u}_\omega$ can
not be obtained explicitly. This is a complication when one is doing a
linearization of the equations \eqref{EL-cart} about the trivial solution as
the coefficients in the linearized operator in general will be (non explicit)
functions of $\ts{x}$ (cf. \eqref{LEL-cartf}).

\subsection{The linearized problem: strong ellipticity}\label{Lin}
Proceeding formally, if we let $\ts{v}$ be a smooth variation of 
$\ts{u}_\omega$, then the linearization of \eqref{EL-cart} about 
$\ts{u}_\omega$ is given by
\begin{subequations}\label{LEL-cartf}
 \begin{eqnarray}
&\Div\ts{\mc{A}}(\nabla\ts{u}_\omega)[\nabla\ts{v}]=\rho_0\omega^2\,
\nabla((\nabla\ts{v})\ts{t})\ts{t},
\quad\ts{x}\in\Omega,\label{LELpdef}&\\
&\left.\ts{v}\right|_{\Gamma_d}=\ts{0},\quad 
\left.\ts{\mc{A}}(\nabla\ts{u}_\omega)[\nabla\ts{v}]\cdot\ts{n}\right|_{\Gamma_f
}=\ts{0}.\label{LELbcf}&
 \end{eqnarray}
\end{subequations}
We now look for an expression for 
$\ts{\mc{A}}(\nabla\ts{u}_\omega)[\nabla\ts{v}]$.

With the notation
\begin{equation}\label{norm_base}
 \hat{\ts{x}}=\dfrac{\ts{x}}{R},\quad \hat{\ts{t}}=\dfrac{\ts{t}}{R},
\end{equation}
where $R^2=x^2+y^2$, we can write that
\[
 \nabla\ts{u}_\omega=\deru{r_\omega}(R)\,\hat{\ts{x}}\otimes\hat{\ts{x}}+
 \frac{r_\omega(R)}{R}\,\hat{\ts{t}}\otimes\hat{\ts{t}},\quad 
(\Adj\nabla\ts{u}_\omega)^T=\deru{r}_\omega(R)\,\hat{\ts{t}}\otimes\hat{\ts{t}}+
 \frac{r_\omega(R)}{R}\,\hat{\ts{x}}\otimes\hat{\ts{x}}.
\]
and
\[
 \nabla\ts{v}=((\nabla\ts{v})\hat{\ts{x}})\otimes\hat{\ts{x}}+
 ((\nabla\ts{v})\hat{\ts{t}})\otimes\hat{\ts{t}}.
\]
Hence
\begin{subequations}\label{triv_inprod}
\begin{eqnarray}
\nabla\ts{v}:\nabla\ts{u}_\omega&=&
\deru{r_\omega}(R)((\nabla\ts{v})\hat{\ts{x}})\cdot\hat{\ts{x}}
+ \frac{r_\omega(R)}{R}((\nabla\ts{v})\hat{\ts{t}})\cdot\hat{\ts{t}},\\
\nabla\ts{v}:(\Adj\nabla\ts{u}_\omega)^T&=&
\frac{r_\omega(R)}{R}((\nabla\ts{v})\hat{\ts{x}})\cdot\hat{\ts{x}}
+ \deru{r_\omega}(R)((\nabla\ts{v})\hat{\ts{t}})\cdot\hat{\ts{t}}.
\end{eqnarray}
\end{subequations}
If we let $\ts{B}=\ts{\mc{A}}(\nabla\ts{u}_\omega)[\nabla\ts{v}]$, then using 
\eqref{etensor} and \eqref{triv_inprod} we get that
\begin{eqnarray}
\ts{B}&=&2\sigma_{,1}\nabla\ts{v}+2(A_1((\nabla\ts{v})\hat{\ts{x}})\cdot
\hat{\ts{x}}+A_2((\nabla\ts{v})\hat{\ts{t}})\cdot\hat{\ts{t}})
\nabla\ts{u}_\omega+\nonumber\\
&&\sigma_{,2}(\Adj\nabla\ts{v})^T+(B_1((\nabla\ts{v})\hat{\ts{x}})\cdot
\hat{\ts{x}}+B_2((\nabla\ts{v})\hat{\ts{t}})\cdot\hat{\ts{t}})
(\Adj\nabla\ts{u}_\omega)^T,\label{triv_etensor}
\end{eqnarray}
where
\begin{subequations}\label{ecoefs}
\begin{eqnarray}
A_1=2\sigma_{,11}\deru{r}_\omega+\sigma_{,12}\frac{r_\omega}{R},&&
A_2=2\sigma_{,11}\frac{r_\omega}{R}+\sigma_{,12}\deru{r}_\omega,\\
B_1=2\sigma_{,21}\deru{r}_\omega+\sigma_{,22}\frac{r_\omega}{R},&&
B_2=2\sigma_{,21}\frac{r_\omega}{R}+\sigma_{,22}\deru{r}_\omega.
\end{eqnarray}
\end{subequations}
Setting $\ts{v}=(h,q)$, we get from \eqref{norm_base} that
\begin{subequations}\label{tpcoefs}
\begin{eqnarray}
 ((\nabla\ts{v})\hat{\ts{x}})\cdot\hat{\ts{x}}&=&
 \frac{1}{R^2}(x^2h_x+xy(h_y+q_x)+y^2q_y),\\
 ((\nabla\ts{v})\hat{\ts{t}})\cdot\hat{\ts{t}}&=&
 \frac{1}{R^2}(y^2h_x-xy(h_y+q_x)+x^2q_y).
\end{eqnarray}
\end{subequations}
A lenghty but otherwise elementary calculation using \eqref{se_triv_sol}, 
\eqref{triv_etensor}, \eqref{ecoefs}, and \eqref{tpcoefs} shows 
that
\begin{subequations}\label{triv_etensor_comp}
\begin{eqnarray}
 B_{11}&=&\frac{1}{R^4}\Big[(\Psi_{,11}x^4+2(\Psi_{,12}+\beta_1
 )x^2y^2+\Psi_{,22}y^4)h_x\nonumber\\
 &&+((\Psi_{,11}-\Psi_{,12}-\beta_1)x^2+
 (\Psi_{,12}-\Psi_{,22}+\beta_1)y^2)xy(h_y+q_x)\nonumber\\
 &&+(\Psi_{,12}x^4+(\Psi_{,11}+\Psi_{,22}-2\beta_1)x^2y^2+\Psi_{,12}y^4) 
q_y\Big],\\
B_{12}&=&\frac{xy}{R^4}\Big[\big[(\Psi_{,11}-\Psi_{,12}-\beta_1)x^2+
 (\Psi_{,12}-\Psi_{,22}+\beta_1)y^2\big]h_x\nonumber\\
 &&+\big[(\Psi_{,11}-\Psi_{,12}-\beta_1)y^2+
 (\Psi_{,12}-\Psi_{,22}+\beta_1)x^2\big]q_y\Big]\nonumber\\
 &&+\Big[2\sigma_{,1}+\frac{x^2y^2}{R^4}(\Psi_{,11}+\Psi_{,22}
 -2\Psi_{,12}-2\beta_1)\Big]h_y\nonumber\\
 &&+\Big[-\sigma_{,2}+\frac{x^2y^2}{R^4}(\Psi_{,11}+\Psi_{,22}
 -2\Psi_{,12}-2\beta_1)\Big]q_x,\\
 B_{21}&=&\frac{xy}{R^4}\Big[\big[(\Psi_{,11}-\Psi_{,12}-\beta_1)x^2+
 (\Psi_{,12}-\Psi_{,22}+\beta_1)y^2\big]h_x\nonumber\\
 &&+\big[(\Psi_{,11}-\Psi_{,12}-\beta_1)y^2+
 (\Psi_{,12}-\Psi_{,22}+\beta_1)x^2\big]q_y\Big]\nonumber\\
 &&+\Big[-\sigma_{,2}+\frac{x^2y^2}{R^4}(\Psi_{,11}+\Psi_{,22}
 -2\Psi_{,12}-2\beta_1)\Big]h_y\nonumber\\
 &&+\Big[2\sigma_{,1}+\frac{x^2y^2}{R^4}(\Psi_{,11}+\Psi_{,22}
 -2\Psi_{,12}-2\beta_1)\Big]q_x,\\
B_{22}&=&\frac{1}{R^4}\Big[(\Psi_{,12}x^4+(\Psi_{,11}+\Psi_{,22}
-2\beta_1)x^2y^2+\Psi_{,12}y^4)h_x\nonumber\\
 &&+((\Psi_{,11}-\Psi_{,12}-\beta_1)y^2+
 (\Psi_{,12}-\Psi_{,22}+\beta_1)x^2)xy(h_y+q_x)\nonumber\\
 &&+(\Psi_{,11}y^4+2(\Psi_{,12}+\beta_1
 )x^2y^2+\Psi_{,22}x^4)q_y\Big],
\end{eqnarray}
\end{subequations}
where $\beta_1=2\sigma_{,1}-\sigma_{,2}$ and the partial derivatives of $\Psi$ 
and $\sigma$ are evaluated at their corresponding arguments using $r_\omega$.
If we replace $\nabla\ts{v}$ in \eqref{triv_etensor} with $\ts{a}\otimes\ts{b}$ 
where $\ts{a}$
and $\ts{b}$ are nonzero vectors in $\Real^2$, then
\begin{eqnarray}
 \ts{a}\otimes\ts{b}:\mc{A}(\nabla\ts{u}_\omega)[\ts{a}\otimes\ts{b}]
 &=&2\sigma_{,1}\norm{\ts{a}}^2
\norm{\ts{b}}^2+(\Psi_{,11}-2\sigma_{,1})(\ts{a}\cdot\ts{\hat{x}})^2(\ts{b}
\cdot\ts{\hat{x}})^2+ \nonumber\\ 
&&2(\Psi_{,12}-\sigma_{,2})(\ts{a}\cdot\ts{\hat{x}})(\ts{b}\cdot\ts{\hat{x}} 
)(\ts{a}\cdot\ts{\hat{t}})(\ts{b}\cdot\ts{\hat{t}})+\nonumber\\ 
&&(\Psi_{,22}-2\sigma_{,1})(\ts{a}\cdot\ts{\hat{t}})^2(\ts{b}\cdot\ts{\hat{t}} 
)^2.\label{SEmech}
\end{eqnarray}

For the right hand side of \eqref{LELpdef}, note that
\begin{equation}\label{tang_2nd_grad}
 \nabla((\nabla\ts{v})\ts{t})\ts{t}
=\Div[((\nabla\ts{v})\ts{t})\otimes\ts{t}].
\end{equation}
Setting $\nabla\ts{v}$ to $\ts{a}\otimes\ts{b}$ in the tensor 
$((\nabla\ts{v})\ts{t})\otimes\ts{t}$, we get that
\[
 \ts{a}\otimes\ts{b}:[((\ts{a}\otimes\ts{b})\ts{t})\otimes\ts{t}]=
 R^2(\ts{b}\cdot\ts{\hat{t}})^2\norm{\ts{a}}^2.
\]
Using this and \eqref{SEmech} we get that strong 
ellipticity for \eqref{LELpdef} holds provided
\begin{multline}\label{strongE}
 2\sigma_{,1}\norm{\ts{a}}^2 
\norm{\ts{b}}^2+(\Psi_{,11}-2\sigma_{,1})(\ts{a}\cdot\ts{\hat{x}})^2(\ts{b}
\cdot\ts{\hat{x}})^2+
2(\Psi_{,12}-\sigma_{,2})(\ts{a}\cdot\ts{\hat{x}})(\ts{b}\cdot\ts{\hat{x}})(\ts{
a}\cdot\ts{\hat{t}})(\ts{b}\cdot\ts{\hat{t}})+\\
(\Psi_{,22}-2\sigma_{,1})(\ts{a}\cdot\ts{\hat{t}})^2(\ts{b}\cdot\ts{\hat{t}})^2-
 \rho_0\omega^2R^2(\ts{b}\cdot\ts{\hat{t}})^2\norm{\ts{a}}^2>0,
\end{multline}
for all nonzero $\ts{a}$ and $\ts{b}$ in $\Real^2$. Taking successively
$\ts{a}=\ts{b}=\ts{\hat{x}}$, $\ts{a}=\ts{b}=\ts{\hat{t}}$,
$\ts{a}=\ts{\hat{x}}$ and $\ts{b}=\ts{\hat{t}}$, leads to
\begin{equation}\label{SE_triv_sol}
 \Psi_{,11}>0,\quad\Psi_{,22}-\rho_0\omega^2R^2>0,
 \quad 2\sigma_{,1}-\rho_0\omega^2R^2>0.
\end{equation}
We now give an additional condition which together with \eqref{SE_triv_sol} 
guarantees that strong ellipticity for \eqref{LELpdef} holds.
\begin{lem}
 Let \eqref{SE_triv_sol} hold and assume that the matrix
 \begin{equation}\label{SE_triv_sol2}
  \left(\begin{array}{cc}\Psi_{,11}&\Psi_{,12}-\sigma_{,2}\\
         \Psi_{,12}-\sigma_{,2}&\Psi_{,22}-\rho_0\omega^2R^2
        \end{array}
\right),
 \end{equation}
is positive definite. Then the inequality \eqref{strongE} holds.
\end{lem}
\begin{prueba}
 That the diagonal entries of this matrix are positive follows from 
\eqref{SE_triv_sol}. Using the notation $a_1=\ts{a}\cdot\ts{\hat{x}}$ and 
$a_1=\ts{a}\cdot\ts{\hat{t}}$, similar for $\ts{b}$, we can write the left hand 
side of \eqref{strongE} as
\begin{multline*}
 (2\sigma_{,1}-\rho_0\omega^2R^2)\norm{\ts{a}}^2b_2^2+2\sigma_{,1}a_2^2b_1^2
+\Psi_{,11}a_1^2b_1^2+\\
2(\Psi_{,12}-\sigma_{,2})a_1b_1a_2b_2+(\Psi_{,22}-2\sigma_{,1})a_2^2b_2^2=
(2\sigma_{,1}-\rho_0\omega^2R^2)\norm{\ts{a}}^2b_2^2+\ts{p}^T\ts{M}\ts{p},
\end{multline*}
where $\ts{M}$ is given by \eqref{SE_triv_sol2} and $\ts{p}=(a_1b_1,a_2b_2)^T$. 
The result now follows from \eqref{SE_triv_sol} and the positive definiteness 
of $\ts{M}$.
\end{prueba}

\subsubsection*{Hadamard--Green type materials}
For a Hadamard--Green type material the function $\sigma$ is given by
\[
 \sigma(a,b)=\frac{\kappa}{2}\,a+h(b).
\]
Hence
\[
 \sigma_{,1}(a,b)=\frac{\kappa}{2},\quad\sigma_{,2}(a,b)=
 \deru{h}(b).
\]
It follows that
\[
 \Psi_{,11}=\kappa+v_2^2\derd{h}(v_1v_2),\quad\Psi_{,12}=
 \deru{h}(v_1v_2)+v_1v_2\derd{h}(v_1v_2),\quad
 \Psi_{,22}=\kappa+v_1^2\derd{h}(v_1v_2),
\]
where $(v_1,v_2)=(\deru{r}_{\omega}(R),r_{\omega}(R))$. Using these, the left 
hand side of \eqref{strongE} reduces to
\begin{multline}\label{strongE_HG}
 \kappa\norm{\ts{a}}^2 
\norm{\ts{b}}^2+\derd{h}(v_1v_2)\left[v_2^2(\ts{a}\cdot\ts{\hat{x}})^2(\ts{b}
\cdot\ts{\hat{x}})^2+
2v_1v_2(\ts{a}\cdot\ts{\hat{x}})(\ts{b}\cdot\ts{\hat{x}})(\ts{
a}\cdot\ts{\hat{t}})(\ts{b}\cdot\ts{\hat{t}})+\right.\\\left.
v_1^2(\ts{a}\cdot\ts{\hat{t}})^2(\ts{b}\cdot\ts{\hat{t}})^2\right]-
 \rho_0\omega^2R^2(\ts{b}\cdot\ts{\hat{t}})^2\norm{\ts{a}}^2,
\end{multline}
which after some manipulations, it is greater than or equal to
\[
 (\kappa-\rho_0\omega^2R^2)\norm{\ts{a}}^2 
\norm{\ts{b}}^2+v_2^2\derd{h}(v_1v_2)\left((\ts{a}\cdot\ts{\hat{x}})(\ts{b}
\cdot\ts{\hat{x}})+\frac{v_1}{v_2}
(\ts{a}\cdot\ts{\hat{t}})(\ts{b}\cdot\ts{\hat{t}})\right)^2.
\]
As $\ts{a}$ and $\ts{b}$ are both nonzero and $\derd{h}>0$, we get that 
\eqref{strongE_HG} is positive whenever \eqref{SE_triv_sol} holds.

\subsection{The complementing condition}\label{CC}
The complementing condition (CC) is an algebraic compatibility requirement 
between the principal part of a linear elliptic partial
differential operator
and the principal part of the corresponding boundary operators. To get this 
compatibility requirement one must analyze an auxiliary boundary value problem, 
associated to \eqref{LEL-cartf}. If $\ts{x}_0\in\Gamma_f$ and $\ts{n}_0$ is 
the normal to $\Gamma_f$ at $\ts{x}_0$, then this auxiliary problem is given 
by:
\begin{subequations}\label{BVPCC}
 \begin{eqnarray}
&\Div\ts{\mc{A}}_{0,\omega}[\nabla\ts{v}]-\rho_0\omega^2\,
\nabla((\nabla\ts{v})\ts{t})\ts{t}=\alpha^2\ts{v},
\quad\ts{x}\in\mathcal{H},\label{CCpde}&\\
&\left.\ts{\mc{A}}_{0,\omega}
[\nabla\ts{v}]\cdot\ts{n}_0\right|_{\Gamma_f
}=\ts{0}.\label{CCbc}&
 \end{eqnarray}
\end{subequations}
where $\ts{\mc{A}}_{0,\omega}=\ts{\mc{A}}(\nabla\ts{u}_\omega(\ts{x}_0))$ and
\[
 \mathcal{H}=\set{\ts{x}\in\Real^2\,:\,(\ts{x}-\ts{x}_0)\cdot\ts{n}_0<0}.
\]
We look for solutions of \eqref{BVPCC} of the form
\begin{equation}\label{bdd_exp}
\ts{v}(\ts{x})=\ts{w}((\ts{x}-\ts{x}_0)\cdot\ts{n}_0)\me^{\imath\tsg{\xi}
\cdot(\ts{x}-\ts{x}_0)},\quad\ts{x}\in\mathcal{H},
\end{equation}
where $\tsg{\xi}\in\Real^2$ is nonzero and with $\tsg{\xi}\cdot\ts{n}_0=0$, 
and where $\ts{w}(s)\To\ts{0}$ as $s\To-\infty$. These functions are called 
\textit{bounded exponentials}. We recall that:
\begin{enumerate}[i)]
 \item 
 If for $\alpha=0$, the only bounded exponential solution of \eqref{BVPCC} is 
the one with $\ts{w}\equiv0$, then we say that the boundary value problem 
\eqref{LEL-cartf} satisfy the \textit{complementing condition} at the pair 
$(\ts{x}_0,\ts{n}_0)$.
\item
If for $\alpha\ne0$, the only bounded exponential solution of \eqref{BVPCC} is 
the one with $\ts{w}\equiv0$, then we say that the boundary value problem 
\eqref{LEL-cartf} satisfy the \textit{Agmon's condition} at the pair 
$(\ts{x}_0,\ts{n}_0)$.
\end{enumerate}
If both, the complementing condition and Agmon’s condition hold, then we
say that the strong complementing condition holds. We should mention that as far
as we know, the first who used the complementing condition and considered some
of its consequences in elasticity was Thompson \cite{Th69} who studied the
linearized traction boundary value problem of the equations of three dimensional
elasticity. Thompson also showed that violations of the complementing condition
are equivalent to the existence of Rayleigh waves of certain type, thus
providing a physical interpretation for violation of the complementing condition
from within a dynamical setting.

By the symmetry of $\Omega$ it is enough to take $\ts{x}_0=(1,0)$ and 
$\ts{n}_0=(1,0)$. Using this in \eqref{triv_etensor_comp} and 
\eqref{tang_2nd_grad}, we get that \eqref{BVPCC} reduces to
\begin{subequations}\label{CCred}
 \begin{eqnarray}
&\displaystyle\Psi_{,11}^{0,\omega}h_{xx}+(\Psi_{,12}^{0,\omega}-
\sigma_{,2}^{0,\omega})q_{xy}+
(2\sigma_{,1}^{0,\omega}-\rho_0\omega^2)h_{yy}
=\alpha^2h,\quad\mbox{in }\mathcal{H},&\label{CCrpde1}\\
 &\displaystyle2\sigma_{,1}^{0,\omega}q_{xx}
+(\Psi_{,12}^{0,\omega}-\sigma_{,2}^{0,\omega})h_{xy}
+(\Psi_{,22}^{0,\omega}-\rho_0\omega^2)q_{yy},
=\alpha^2q,\quad\mbox{in }\mathcal{H},&\label{CCrpde2}\\
&\Psi_{,11}^{0,\omega}h_x+\Psi_{,12}^{0,\omega}q_y=0,
\quad2\sigma_{,1}^{0,\omega}q_x-\sigma_2^{0,\omega}h_y=0,
\quad\mbox{on }\partial\mathcal{H},&\label{CCrbc1}
 \end{eqnarray}
\end{subequations}
where $\Psi_{,11}^{0,\omega}=\Psi_{,11}(\deru{r}_\omega(1),r_\omega(1))$, etc.
It follows from \eqref{SE_triv_sol} that strong
ellipticity for this system implies that
\begin{subequations}\label{SE_CC_trv}
\begin{eqnarray}\label{SE_CCr}
&\Psi_{,11}^{0,\omega}>0,\quad\Psi_{,22}^{0,\omega}-\rho_0\omega^2>0,
\quad2\sigma_{,1}^{0,\omega}-\rho_0\omega^2>0.&\label{SE_CCr1}\\
&2(2\sigma_{,1}^{0,\omega}-\rho_0\omega^2)+\Psi_{,11}^{0,\omega}
+\Psi_{,22}^{0,\omega}>\pm
2(\Psi_{,12}^{0,\omega}-\sigma_{,2}^{0,\omega}).\label{SE_CCr2}&
\end{eqnarray}
\end{subequations}
For $\ts{x}_0=(1,0)$ and $\ts{n}_0=(1,0)$, the bounded exponential ansat 
\eqref{bdd_exp} reduces to
\[
 \ts{v}(x,y)=\ts{w}(x-1)\me^{\imath\xi y},\quad x<1,\quad y\in\Real,
\]
with $\xi\ne0$. Writing
$\ts{w}=(p_1,p_2)$ and setting $h(x,y)=p_1(x-1)\me^{i\xi y}$ and
$q(x,y)=p_2(x-1)\me^{i\xi y}$, we get from \eqref{CCred} that
\begin{subequations}\label{CC-be}
 \begin{eqnarray}
 &\displaystyle\Psi_{,11}^{0,\omega}\derd{p_1}(s)+
i\xi(\Psi_{,12}^{0,\omega}-\sigma_{,2}^{0,\omega})\deru{p_2}(s)-
[\xi^2(2\sigma_{,1}^{0,\omega}-\rho_0\omega^2)+\alpha^2]p_1(s)
=0,\quad s<0,&\label{CCode1}\\
 &\displaystyle2\sigma_{,1}^{0,\omega}\derd{p_2}(s)
+i\xi(\Psi_{,12}^{0,\omega}-\sigma_{,2}^{0,\omega})\deru{p_1}(s)
-[\xi^2(\Psi_{,22}^{0,\omega}-\rho_0\omega^2)+\alpha^2]p_2(s),
=0\quad s<0,&\label{CCode2}\\
&\Psi_{,11}^{0,\omega}\deru{p_1}(0)+i\xi\Psi_{,12}^{0,\omega}p_2(0)=0,
\quad2\sigma_{,1}^{0,\omega}\deru{p_2}(0)-
i\xi\sigma_{,2}^{0,\omega}p_1(0)=0,&\label{CCbebc1}
\end{eqnarray}
\end{subequations}
where we have set $s=x-1$. Now as for solutions of
\eqref{CCode1}--\eqref{CCode2} we take $(p_1(R),
p_2(R))=\me^{\lambda s}(v_1,v_2)$, where $(v_1,v_2)$ is a nonzero vector
in $\Real^2$. Upon substitution of this ansatz into
\eqref{CCode1}--\eqref{CCode2}
we get the following system of equations:
\[
\left[\begin{array}{cc}
\Psi_{,11}^{0,\omega}\lambda^2
-[\xi^2(2\sigma_{,1}^{0,\omega}-\rho_0\omega^2)+\alpha^2]&
i\xi(\Psi_{,12}^{0,\omega}-\sigma_{,2}^{0,\omega})\lambda\\
i\xi(\Psi_{,12}^{0,\omega}-\sigma_{,2}^{0,\omega})\lambda
&2\sigma_{,1}^{0,\omega}\lambda^2-[\xi^2(\Psi_{,22}^{0,\omega}
-\rho_0\omega^2)+\alpha^2]
\end{array}\right]
\left[\begin{array}{c}v_1\\v_2\end{array}\right]=
\left[\begin{array}{c}0\\0\end{array}\right],
\]
which has nontrivial solutions $(v_1,v_2)$ provided
\[
 [\Psi_{,11}^{0,\omega}\lambda^2
-\xi^2(2\sigma_{,1}^{0,\omega}-\rho_0\omega^2)-\alpha^2][
2\sigma_{,1}^{0,\omega}\lambda^2-\xi^2(\Psi_{,22}^{0,\omega}
-\rho_0\omega^2)-\alpha^2]
+\xi^2(\Psi_{,12}^{0,\omega}-\sigma_{,2}^{0,\omega})^2\lambda^2=0,
\]
or
\begin{multline}\label{ccroots}
 2\sigma_{,1}^{0,\omega}\Psi_{,11}^{0,\omega}\lambda^4
 +[\xi^2(\Psi_{,12}^{0,\omega}-\sigma_{,2}^{0,\omega})^2-
 \Psi_{,11}^{0,\omega}[\xi^2(\Psi_{,22}^{0,\omega}
-\rho_0\omega^2)+\alpha^2]-
2\sigma_{,1}^{0,\omega}[\xi^2(2\sigma_{,1}^{0,\omega}
-\rho_0\omega^2)+\alpha^2]]
\lambda^2\\+[\xi^2(2\sigma_{,1}^{0,\omega}-\rho_0\omega^2)+\alpha^2]
[\xi^2(\Psi_{,22}^{0,\omega}-\rho_0\omega^2)+\alpha^2]=0.
\end{multline}
Conditions \eqref{SE_CCr1} imply that the coefficient of the leading term 
and the constant coefficient in this polynomial are both positive. The roots of 
\eqref{ccroots} are given by $\pm\mu_1(\omega,\xi,\alpha)
,\pm\mu_2(\omega,\xi,\alpha)$ where the $\mu_i$'s are either positive
or complex with positive real part. Hence, assuming $\mu_1\ne\mu_2$, the
general
solution of \eqref{CCode1}--\eqref{CCode2} which is bounded as $s\To-\infty$,
is given by
\begin{equation}\label{ccbddsol}
 \left(\begin{array}{cc}p_1(s)\\p_2(s)\end{array}\right)=
A\me^{\mu_1s}\left(\begin{array}{cc}
Q_1\\P_1\end{array}\right)+
B\me^{\mu_2s}\left(\begin{array}{cc}
Q_2\\P_2\end{array}\right),
\end{equation}
where
\[
 Q_i=-i\xi(\Psi_{,12}^{0,\omega}-\sigma_{,2}^{0,\omega})\mu_i,\quad
P_i=\Psi_{,11}^{0,\omega}\mu_i^2
-[\xi^2(2\sigma_{,1}^{0,\omega}-\rho_0\omega^2)+\alpha^2],
\quad i=1,2,
\]
and $A,B$ are arbitrary constants. The boundary conditions \eqref{CCbebc1} now 
imply that
\[
\left(\begin{array}{cc}\Psi_{,11}^{0,\omega}Q_1\mu_1
+i\xi\Psi_{,12}^{0,\omega}P_1&
\Psi_{,11}^{0,\omega}Q_2\mu_2
+i\xi\Psi_{,12}^{0,\omega}P_2\\
2\sigma_{,1}^{0,\omega}\mu_1P_1-i\xi\sigma_{,2}^{0,\omega}Q_1&
2\sigma_{,1}^{0,\omega}\mu_2P_2-i\xi\sigma_{,2}^{0,\omega}Q_2\end{array}\right)
\left(\begin{array}{cc}A\\B\end{array}\right)=
\left(\begin{array}{cc}0\\0\end{array}\right).
\]

We now specialized to the case $\alpha=0$ to get conditions under which the
complementing condition holds. In this case the roots of \eqref{ccroots} are
given by $\pm\xi\hat{\mu}_1(\omega),\pm\xi\hat{\mu}_2(\omega)$ where
the $\hat{\mu}_i$'s are either positive or complex with positive real part. The
previous system reduces now to
\[
\left(\begin{array}{cc}\Psi_{,11}^{0,\omega}\hat{Q}_1\hat{\mu}_1
+\Psi_{,12}^{0,\omega}\hat{P}_1&
\Psi_{,11}^{0,\omega}\hat{Q}_2\hat{\mu}_2
+\Psi_{,12}^{0,\omega}\hat{P}_2\\
2\sigma_{,1}^{0,\omega}\hat{\mu}_1\hat{P}_1+\sigma_{,2}^{0,\omega}\hat{Q}_1&
2\sigma_{,1}^{0,\omega}\hat{\mu}_2\hat{P}_2+\sigma_{,2}^{0,\omega}\hat{Q}_2
\end{array} \right)
\left(\begin{array}{cc}A\\B\end{array}\right)=
\left(\begin{array}{cc}0\\0\end{array}\right),
\]
where
\[
 \hat{Q}_i=-(\Psi_{,12}^{0,\omega}-\sigma_{,2}^{0,\omega})\hat{\mu}_i,\quad
\hat{P}_i=\Psi_{,11}^{0,\omega}\hat{\mu}_i^2
-2\sigma_{,1}^{0,\omega}+\rho_0\omega^2,
\quad i=1,2.
\]
Thus have the following result:
\begin{thm}\label{CCfail}
 If $\hat{\mu}_1(\omega)\ne\hat{\mu}_2(\omega)$. then the
complementing condition fails for the boundary value problem
\eqref{LEL-cartf} if and only if $g(\omega,\rho_0)=0$ where
\begin{multline}\label{CCdet}
 g(\omega,\rho_0)=(\Psi_{,11}^{0,\omega}\hat{Q}_1\hat{\mu}_1
+\Psi_{,12}^{0,\omega}\hat{P}_1)
(2\sigma_{,1}^{0,\omega}\hat{\mu}_2\hat{P}_2
+\sigma_{,2}^{0,\omega}\hat{Q}_2)-\\
 (\Psi_{,11}^{0,\omega}\hat{Q}_2\hat{\mu}_2
+\Psi_{,12}^{0,\omega}\hat{P}_2)
 (2\sigma_{,1}^{0,\omega}\hat{\mu}_1\hat{P}_1
 +\sigma_{,2}^{0,\omega}\hat{Q}_1).
\end{multline}
\end{thm}

If we let
\[
 \ts{v}(R,\mu,\xi,\omega)=\xi^2\me^{\xi\mu
s}\left(\begin{array}{cc}i\hat{Q}(\mu,\omega)\\
\hat{P}(\mu,\omega)\end{array}\right),
\]
where
\[
\hat{Q}(\mu,\omega)=-(\Psi_{,12}^{0,\omega}-\sigma_{,2}^{0,\omega})\mu,\quad
\hat{P}(\mu,\omega)=\Psi_{,11}^{0,\omega}\mu^2
-2\sigma_{,1}^{0,\omega}+\rho_0\omega^2,
\]
then for any value of $\omega$ such that
$\hat{\mu}_1(\omega)=\hat{\mu_2}(\omega)$, we have
to replace \eqref{ccbddsol} with
\[
\left(\begin{array}{cc}p_1(s)\\p_2(s)\end{array}\right)=
A\ts{v}(s,\hat{\mu}_1(\omega),\xi,\omega)+
B\left.\pd{\ts{v}(R,\mu,\xi,\omega)}{\mu}\right|_{\mu=\hat{\mu}_1(\omega)}.
\]
This general solution when substituted into \eqref{CCbebc1} gives the condition
for possible failure of the complementing condition when
$\mu_1(\omega)=\mu_2(\omega)$, namely that
\begin{multline}
[(\Psi_{,12}^{0,\omega}-\sigma_{,2}^{0,\omega})\sigma_{,2}^{0,\omega}
-2\sigma_{,1}^{0,\omega}P(\hat{\mu}_1,\omega)][\Psi_{,11}^{0,\omega}
\sigma_{,2}^{0,\omega}\hat{\mu}_1^2+\Psi_{,12}^{0,\omega}
(2\sigma_{,1}^{0,\omega}-\rho_0\omega^2)]+\\
4\Psi_{,11}^{0,\omega}\sigma_{,1}^{0,\omega}\hat{\mu}_1^2
[\Psi_{,11}^{0,\omega}\sigma_{,2}^{0,\omega}\hat{\mu}_1^2
-\Psi_{,12}^{0,\omega}(2\sigma_{,1}^{0,\omega}-\rho_0\omega^2)]=0.
\label{CCdetr}
\end{multline}

The function $g$ is Theorem \ref{CCfail} can be written as
\begin{multline*}
 g(\omega,\rho_0)=2\sigma_{,1}^{0,\omega}\Psi_{,11}^{0,\omega}(\hat{Q}_1
 \hat{P}_2-\hat{Q}_2\hat{P}_1)\hat{\mu}_1\hat{\mu}_2+2\sigma_{,1}^{0,\omega}
 \Psi_{,12}^{0,\omega}\hat{P}_1\hat{P}_2(\hat{\mu}_2-\hat{\mu}_1)\\
 +\sigma_{,2}^{0,\omega}\Psi_{,11}^{0,\omega}\hat{Q}_1\hat{Q}_2
(\hat{\mu}_1-\hat{\mu}_2)+\sigma_{,2}^{0,\omega}\Psi_{,12}^{0,\omega}
(\hat{Q}_2\hat{P}_1-\hat{Q}_1\hat{P}_2)
\end{multline*}
Since
\[
 \hat{Q}_1\hat{P}_2-\hat{Q}_2\hat{P}_1=(\Psi_{,12}^{0,\omega}-
\sigma_{,2}^{0,\omega})(\Psi_{,11}^{0,\omega}\hat{\mu}_1\hat{\mu}_2
 +2\sigma_{,1}^{0,\omega}-\rho_0\omega^2) (\hat{\mu}_1-\hat{\mu}_2),
\]
we get that
\begin{multline*}
 g(\omega,\rho_0)=(\hat{\mu}_1-\hat{\mu}_2)\left[(\Psi_{,12}^{0,\omega}-
\sigma_{,2}^{0,\omega})(\Psi_{,11}^{0,\omega}\hat{\mu}_1\hat{\mu}_2
 +2\sigma_{,1}^{0,\omega}-\rho_0\omega^2)(2\sigma_{,1}^{0,\omega} 
\Psi_{,11}^{0,\omega}\hat{\mu}_1\hat{\mu}_2-\sigma_{,2}^{0,\omega}
\Psi_{,12}^{0,\omega})\right.\\
\left.+\sigma_{,2}^{0,\omega}\Psi_{,11}^{0,\omega}
\hat{Q}_1\hat{Q}_2-2\sigma_{,1}^{0,\omega}\Psi_{,12}^{0,\omega}
\hat{P}_1\hat{P}_2\right].
\end{multline*}

\subsubsection*{Hadamard--Green type materials}
For a Hadamard--Green type material, equation 
\eqref{ccroots} with $\alpha=0$ and $\hat{\mu}=\lambda/\xi$ reduces to (omitting
the arguments of $\derd{h}$)
\begin{multline}\label{ccrootsGH}
 \kappa(\kappa+v_2^2\derd{h})\hat{\mu}^4
 +[(v_1v_2\derd{h})^2-
 (\kappa+v_2^2\derd{h})(\kappa+v_1^2\derd{h}
-\rho_0\omega^2)-\kappa(\kappa-\rho_0\omega^2)]
\hat{\mu}^2\\+(\kappa-\rho_0\omega^2)
(\kappa+v_1^2\derd{h}-\rho_0\omega^2)=0,
\end{multline}
where $(v_1,v_2)=(\deru{r}_{\omega}(1),r_{\omega}(1))$. The coefficient of 
$\hat{\mu}^2$ in this equation simplifies to
\[
 -[(\kappa-\rho_0\omega^2)(2\kappa+v_2^2\derd{h})+\kappa v_1^2\derd{h}].
\]
We recall that strong ellipticity implies that
\begin{equation}\label{SEGH}
\kappa-\rho_0\omega^2>0,\quad\kappa+v_1^2\derd{h}-\rho_0\omega^2>0,
\end{equation}
and that $\derd{h}>0$ by strong convexity of $h(\cdot)$. We now have two  
cases:
\begin{enumerate}[i)]
 \item 
 ($\kappa-\rho_0\omega^2>0$) In this case the coefficient of $\hat{\mu}^2$ in 
\eqref{ccrootsGH} is negative. Thus this equation has either two positive real 
roots (the other two negative) or two complex roots with positive real parts 
(the other two with negative real part). Conditions for failure of the 
complementing condition are given by Theorem \ref{CCfail} or by equation 
\eqref{CCdetr} in this case.
\item
($\kappa-\rho_0\omega^2\le0$) When the first inequality in 
\eqref{SEGH} fails by been equal to zero, \eqref{ccrootsGH} has one positive, 
one negative root, and zero as a double root. As the first inequality in 
\eqref{SEGH} fails by becoming negative, we get by continuity that the 
polynomial to the left of \eqref{ccrootsGH} continues to have negative 
coefficient for $\hat{\mu}^2$ but negative constant coefficient. Thus 
\eqref{ccrootsGH} has exactly one positive root, one negative root, and two 
purely imaginary roots. Consequently the only bounded exponential type 
solutions 
of \eqref{CCred} must have $\ts{w}=\ts{0}$. Hence for the Hadamard--Green type 
materials, after strong ellipticity fails, the complementing condition still 
holds for values of 
$\omega^2\in[\frac{\kappa}{\rho_0},\frac{\kappa}{\rho_0}+\eps]$ for some 
$\eps>0$.
\end{enumerate}

\subsection{Local bifurcation analysis}\label{LBif}
For $0<\beta<1$, let
\begin{subequations}\label{spaces}
\begin{eqnarray}
&\quad\quad X=\set{\ts{v}\in C^{\,2,\beta}(\overline{\Omega},\Real^2)\,:\, 
\ts{v}=\ts{0}\mbox{  on  }\Gamma_d},\quad 
Z=C^{\,0,\beta}(\overline{\Omega},\Real^2),&\label{spaces1}\\
&Y=C^{\,0,\beta}(\overline{\Omega},\Real^2)\times 
C^{1,\beta}(\Gamma_f,\Real^2),&\label{spaces2}
\end{eqnarray}
\end{subequations}
and define the operator $L(\omega):X\To Y$ by:
\begin{equation}\label{Linop}
L(\omega)[\ts{v}]=\big[\Div\mc{B}(\ts{x},\omega,\nabla\ts{u}_\omega)
[\nabla\ts{v}],\,
\ts{\mc{A}}(\nabla\ts{u}_\omega)
[\nabla\ts{v}]\cdot\ts{n}\big],
\end{equation}
where
\[
 \mc{B}(\ts{x},\omega,\nabla\ts{u})
[\nabla\ts{v}]=\mc{A}(\nabla\ts{u})
[\nabla\ts{v}]
-\rho_0\omega^2((\nabla\ts{v})\ts{t})\otimes\ts{t}.
\]
Here we used \eqref{tang_2nd_grad} and that
\[
 \mc{B}(\ts{x},\omega,\nabla\ts{u})[\nabla\ts{v}]
\cdot\ts{n}=\mc{A}(\nabla\ts{u})
[\nabla\ts{v}]\cdot\ts{n},\quad\ts{x}\in\Gamma_f.
\]
We assume enough regularity on the
stored energy function $W$ so as to make the
operator $L(\omega)[\cdot]$ continuous. Also note that
\[
 \ts{G}:\mc{B}(\ts{x},\omega,\nabla\ts{u})[\ts{H}]=
 \ts{H}:\mc{B}(\ts{x},\omega,\nabla\ts{u})[\ts{G}],
\]
for any two second order tensor $\ts{G}$ and $\ts{H}$.

For $\omega$ fixed, we say that $\lambda\in\mathbb{C}$ is a \textit{(linear)
eigenvalue} of the operator $L(\omega)$ if there exists $\ts{v}\ne\ts{0}$ such
that $L(\omega)[\ts{v}]=\lambda[\ts{v},\ts{0}]$. In the next theorem, the term
``spectrum'' refers to that of $L(\omega)$ for $\omega$ fixed. We now have (see
\cite{AgDoNi59}, \cite{AgDoNi64}, \cite{HeSi98}, \cite{SS87}):
\begin{thm}\label{ADN}
Suppose that 
\eqref{strongE} holds, and that the
linearized BVP \eqref{LEL-cartf} satisfy the complementing condition (cf. 
Theorem \ref{CCfail}). Then
\begin{itemize}
\item
 The operator $L(\omega)[\cdot]$ is self--adjoint,
\item
The operator $L(\omega)[\cdot]$ is Fredholm of index zero.
\item
There exists a constant $c>0$ such that for all $\ts{v}\in X$:
\[
\norm{\ts{v}}_X\le c\left[\norm{L(\omega)[\ts{v}]}_Y+\norm{\ts{v}}_Z\right].
\]
\item
 The spectrum of $L(\omega)[\cdot]$ consists of a countable number of real
eigenvalues that have no finite accumulation point.
\item
The eigenspace corresponding to each eigenvalue is finite dimensional.
\item
$L(\omega)[\cdot]$ has a complete orthonormal sequence of eigenfunctions each
of which is contained in $C^\infty(\bar{\Omega})$.
\item
If Agmon's condition holds, then the spectrum of $L(\omega)[\cdot]$ is bounded 
below.
\end{itemize}
\end{thm}

Define the set:
\begin{eqnarray*}
\mc{U}&=&\big\{(\omega,\ts{u})\in\Real\times 
X\,:\,\det(\nabla\ts{u}(\ts{x}))>0,~\forall\, 
\ts{x}\in\overline{\Omega},~\abs{g(\omega,\rho_0)}>0,\\
&&\ts{a}\otimes\ts{b}:
\ts{\mc{B}}(\ts{x},\omega,\nabla\ts{u}(\ts{x}))
[\ts{a}\otimes\ts{b}]>0,~\forall\,\ts{a},
\ts{b}\in\Real^2\backslash\set{\ts{0}},~\ts{x}\in\overline{\Omega}\big\},
\end{eqnarray*}
and the operator $G:\mc{U}\To Y$ by:
\begin{equation}\label{NG}
G(\omega,\ts{u})=\big(\Div\ts{S}(\nabla\ts{u})
-\rho_0\omega^2\,\nabla((\nabla\ts{u})\ts{t})\ts{t},\,
\ts{S}(\nabla\ts{u})\cdot\ts{n}\big).
\end{equation}
The boundary value problem \eqref{EL-cart} is now equivalent to
\[
G(\omega,\ts{u})=\ts{0}.
\]
Note that
\[
G(\omega,\ts{u}_\omega)=\ts{0},\quad\forall\,\omega,
\]
which is just a restatement that $\ts{u}_{\omega}$ is a solution of 
\eqref{EL-cart}. If we assume enough regularity on the stored energy function
$W$ and on $\ts{u}_{\omega}$ as a function 
of $\omega$, then we get that $G\in C^2$. (See \cite{Va88}.) Moreover
\[
G_{\ts{u}}(\omega,\ts{u})[\ts{v}]=\big(\Div\mc{B}(\ts{x},\omega,\nabla\ts{u})[
\nabla\ts{v}],\nabla((\nabla\ts{v})\ts{t})\ts{t},\,
\ts{\mc{A}}(\nabla\ts{u})[\nabla\ts{v}]\cdot\ts{n}\big),
\]
where $G_{\ts{u}}(\omega,\cdot)$ is the Fr\'echet derivative of $G$ with 
respect to its second argument. Note that 
$G_{\ts{u}}(\omega,\ts{u}_\omega)=L(\omega)$. We now have:
\begin{thm}[\cite{HeSi98}, \cite{He2003}, \cite{HeMo2003}]\label{GBT}
Let $G:\mc{U}\To Y$ be as in \eqref{NG}. Let $\omega_*$ be 
such that:
\begin{enumerate}
\item[H1.]
$\mbox{dim ker } L(\omega_*) = 1\,$.
\item[H2.] The linearized problem $L(\omega_*)[\ts{h}] = 
\ts{f}\,$ satisfies
the CC.
\item[H3.] If $\,\mbox{ker}\,L(\omega_*) =
\mbox{span}\set{\,\ts{h}_*}\,$, then
\[
L'(\omega_*)[\ts{h}_*] \,\notin\,
\mbox{range}\,L(\omega_*)\,,\quad\mbox{(crossing condition).}
\]
\end{enumerate}
Then, $\,(\omega_*,\ts{u}_{\omega_*})\,$ is a bifurcation point of a local
continuous branch of non--trivial solutions of
$\,G(\omega,\ts{u}) = \ts{0}\,$. If in addition to (H2), the linearized problem 
$\,L(\omega_*)[\ts{h}] = \ts{f}\,$ satisfies Agmon's 
condition, then this branch can be globally extended to a set $\mc{C}$ 
satisfying at least one of the following alternatives:
\begin{enumerate}
\item[A1.]
$\mc{C}$ is unbounded in $\Real\times X$.
\item[A2.]
$\mc{C}$ comes back to the trivial branch 
$\set{(\omega,\ts{u}_\omega)\,:\,\omega\in\Real}$.
\item[A3.]
Local injectivity ($\det(\nabla\ts{u}(\ts{x}))>0,~\forall\, 
\ts{x}\in\overline{\Omega}$) is violated at some point of $\mc{C}$.
\item[A4.]
Ellipticity fails at some point of $\mc{C}$.
\item[A5.]
The complementing condition fails at some point of $\mc{C}$.
\end{enumerate}
\end{thm}
The value $\omega_*$ in this theorem is such that $\lambda=0$ is a
(linear) eigenvalue of $L(\omega_*)$, and is called a \textit{(nonlinear)
eigenvalue} of the operator $L(\cdot)$. In relation to condition H3 in the
previous theorem we quote the following
result from \cite[Lemma 6.4]{MoPiNeMa2007}
\begin{lem}
Let $\omega_*$ be as in Theorem \ref{GBT}. Then condition
H3 is equivalent to

\begin{equation}
\td{}{\omega}\left.\int_\Omega\nabla\ts{h}_*(\ts{x}):
\ts{\mc{B}}(\ts{x},\omega,\nabla\ts{u}_\omega(\ts{x}))
[\nabla\ts{h}_*(\ts{x})]\,\dif\ts{x}\right|_{\omega=\omega_*}\ne0.
\end{equation}
\end{lem}

\section{Numerical results}\label{Num_results}
In this section we carry out some numerical calculations to illustrate the
results from previous sections for specific constitutive functions and
parameters in the problem. This task is not automatic or trivial as the solution
$r_\omega$ of the boundary value problem \eqref{trivode} and \eqref{trivbc},
in general can not be obtained explicitly.

\subsection{Failure of the complementing condition}
Whether the complementing condition fails or not for a particular problem or
stored energy function, can only be determined numerically because the
solution $r_\omega$ of the boundary value problem \eqref{trivode} and
\eqref{trivbc}, in general can not be obtained explicitly. To compute
approximate solutions of this boundary value problem, we employ a shooting
method technique, in which for a given $\nu>0$, we solve the initial
value problem
\begin{subequations}\label{shootIVP}
\begin{eqnarray}
&\displaystyle\td{\Psi_{,1}}{R}+\frac{\Psi_{,1}}{R}
-\frac{\Psi_{,2}}{R}=-\rho_0\omega^2r(R),
\quad a<R<1,\label{shootIVP1}&\\
&r(a)=A,\quad\deru{r}(a)=\nu,\label{shootIVP2}&
\end{eqnarray}
\end{subequations}
from $R=a$ to $R=1$. If $r_\nu$ represents the solution of this IVP, then the
value of $\nu$ is adjusted so that
\begin{equation}\label{shootIVP3}
\Psi_{,1}(\deru{r_\nu}(1),r_\nu(1))=0.
\end{equation}
This procedure was implemented in MATLAB\texttrademark~using the function
\texttt{fzero} for adjusting the parameter $\nu$ to meet \eqref{shootIVP3}.

We recall that for the stored energy function \eqref{SEp}, the function
$\sigma(\cdot,\cdot)$ is given by
\[
 \sigma(a,b)=\frac{\kappa}{p}\,a^{\frac{p}{2}}+h(b),
\]
where $\kappa>0$, $p\ge2$, and $h\,:\,(0,\infty)\To[0,\infty)$ is a strictly 
convex
function satisfying \eqref{hgrowth}. In particular for the function $h(\cdot)$ 
we use
\begin{equation}\label{h_term}
h(b)=c_1\,b^{\gamma}+c_2\,b^{-\delta},
\end{equation}
where $c_1\ge0$, $c_2\ge0$ and $\gamma,\delta>0$. The reference configuration
is mechanically \textit{stress free} provided:
\[
c_2=\dfrac{\kappa\,2^{\frac{p-2}{2}}+c_1\gamma}{\delta}.
\]

\begin{figure}
\begin{center}
\scalebox{1.0}{\includegraphics[width=0.7\textwidth]{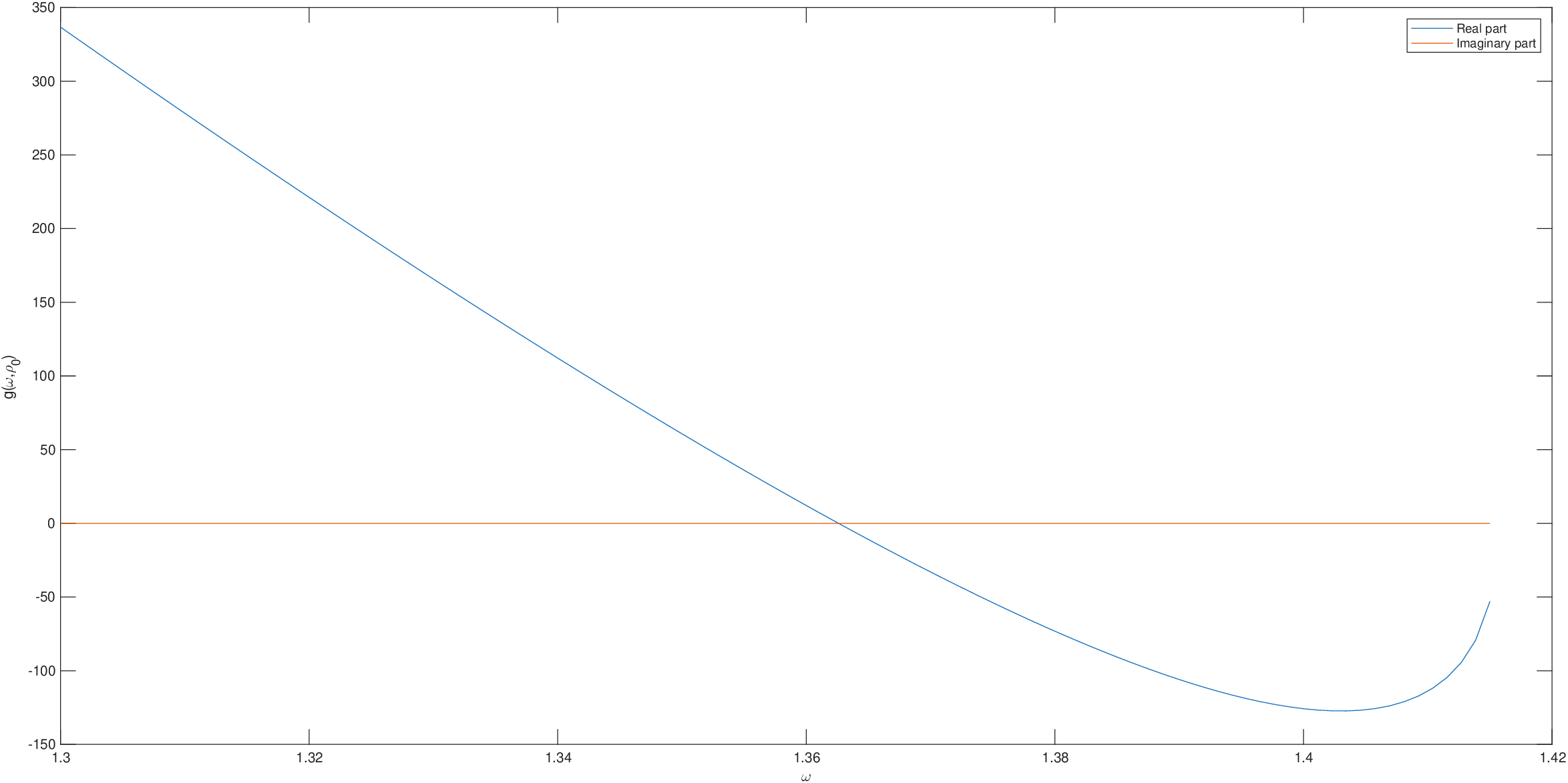}}
\caption{Plot of $g(\cdot,\rho_0)$ for different values of
$\omega$ for a particular Hadamard--Green type material.}\label{fig:1}
\end{center}
\end{figure}

\begin{figure}
\begin{center}
\scalebox{1.0}{\includegraphics[width=0.7\textwidth]{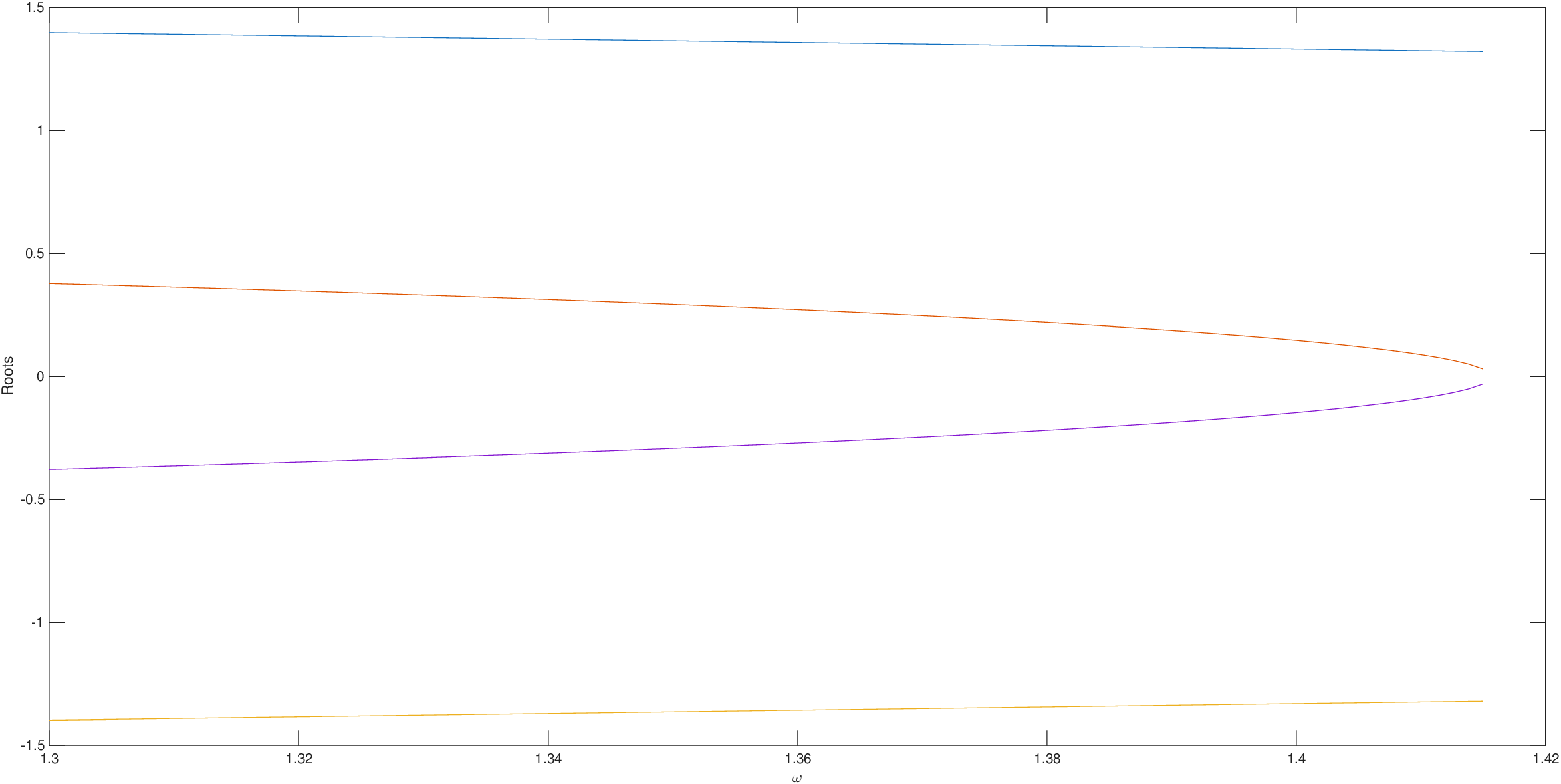}}
\caption{Roots of \eqref{ccroots} divided by $\abs{\xi}$ for $\xi\ne0$, as
function  of
$\omega$ for a particular Hadamard--Green type material.}\label{fig:2}
\end{center}
\end{figure}

For the first set of computations we used the following values
\begin{equation}\label{num_data}
 \kappa=1.0,\quad p=4,\quad c_1=1,\quad \gamma=2.0,\quad \delta=2.0,\quad
 \rho_0=1.0,\quad a=0.5,\quad A=0.5.
\end{equation}
We solved the boundary value problem \eqref{trivode} and \eqref{trivbc} for
different values of $\omega$ in $[1.3,1.415]$ and with the corresponding 
function
$r_\omega$, we evaluated the function $g(\cdot,\rho_0)$ in Theorem
\ref{CCfail}. The results are shown in Figure \ref{fig:1}. Note that there is a
failure of the complementing condition at a value $\omega^*$ of
approximately $1.3625$. In Figure \ref{fig:2} we show the roots of 
\eqref{ccrootsGH} as functions of $\omega$. As $\omega$ approaches a value at 
which strong ellipticity fails (cf. \eqref{SE_CCr}$_3$), equation 
\eqref{ccrootsGH} has zero 
as a double root. (See the discussion after equation \eqref{ccrootsGH} for the 
Hadamard--Green material.) In Table \ref{tab_1} we show the computed values at
which the complementing condition fails using the data \eqref{num_data} but
with different values of $p$:
\begin{table}
\begin{center}
\begin{tabular}{|c||c|c|c|}\hline
$p$&2&3&4\\\hline
$\omega^*$&0.9506&1.1374&1.3625\\\hline
\end{tabular}
\end{center}
\caption{Values of $\omega^*$ at which the complementing condition fails for
the data \eqref{num_data} and different values of $p$.}\label{tab_1}
\end{table}


In the spirit of Section \ref{IncL}, we show in Table \ref{tab_2} the computed
$\omega^*$ at which the complementing condition fails using the data
\eqref{num_data} but with $p=2$ and increasing values of the
\textit{incompressibility} parameter $K$ in that section. The results show that
in the incompressible limit, the computed $\omega^*$ are approaching the
reported value of 0.9553 in \cite{RaOg1987} for the incompressible problem.
\begin{table}
\begin{center}
\begin{tabular}{|c||c|c|c|c|c|c|}\hline
$K$&0&20&40&60&80&100\\\hline
$\omega^*$&0.9506&0.9543&0.9548&0.95493&0.95502&0.95507\\\hline
\end{tabular}
\end{center}
\caption{Computed values of $\omega^*$ in the incompressible limit for $p=2$
in \eqref{num_data}.}\label{tab_2}
\end{table}

\subsection{The minimization scheme}
To compute minimizers of \eqref{functC} we used a Newton type
iteration. With $\omega$ fixed, this method proceeds as follows: define
the linear functional
\begin{equation}\label{lfunc}
F(\ts{u})[\ts{v}]=\int_{\Omega}\left[\ts{S}(\nabla\ts{u}(\ts{x}))-
 \rho_0\omega^2((\nabla\ts{u})\ts{t})\otimes\ts{t}\right]:\nabla\ts{v}(\ts{x})
 \dif\ts{x},\quad\ts{v}\in V,
\end{equation}
where
\begin{equation}\label{sobspace}
V=\set{\ts{v}\in H^1(\Omega)\,:\,\ts{v}=\ts{0}\mbox{ on }\Gamma_d},
\end{equation}
and the bilinear form:
\begin{eqnarray}
B(\ts{u})[\ts{w},\ts{v}]&=&\int_\Omega\left[\ts{\mc{A}}(\nabla\ts{u})
[\nabla\ts{w}]-
 \rho_0\omega^2((\nabla\ts{w})\ts{t})\otimes\ts{t}\right]:\nabla\ts{v}
\,\dif\ts{x},\nonumber\\
&=&\int_\Omega\ts{\mc{B}}(\ts{x},\omega,\nabla\ts{u})
[\nabla\ts{w}]:\nabla\ts{v}
\,\dif\ts{x},\quad\ts{w},\ts{v}\in V.\label{bform}
\end{eqnarray}
Note that
\[
 F(\ts{u})[\ts{v}]=0,\quad\ts{v}\in V,
\]
is the weak form of the boundary value problem \eqref{EL-cart} and
$B(\ts{u})[\cdot,\cdot]$ is the second variation of \eqref{functC}.
Thus Newton's method to minimize \eqref{functC} takes the form:
\begin{enumerate}
\item
Let $\ts{u}_0$ be an initial approximation of the minimizer of \eqref{functC}.
\item
For $n=0,1,2,\ldots$,
\begin{enumerate}[i)]
\item
Compute $\ts{w}_n\in V$ such that,
\begin{equation}\label{NMiter}
B(\ts{u}_n)[\ts{w}_n,\ts{v}]=F(\ts{u}_n)[\ts{v}],\quad\ts{v}\in V.
\end{equation}
\item
Set $\ts{u}_{n+1}=\ts{u}_n-(1-\rho^{n+1})\ts{w}_n$.
\end{enumerate}
\item
Repeat step (2) until the norm of
$\norm{\ts{w}_n}\le\mbox{TOL}\norm{\ts{u}_n}$.
\end{enumerate}
Here $\rho\in(0,1)$ is a parameter used to slowdown the method on the initial
steps and $\mbox{TOL}$ is a ``small'' parameter giving an estimate of the
relative error in the computed solution. We used the
package\footnote{http://www.freefem.org/} FreeFem++ (cf.
\cite{He2012}) for the solutions of the problems \eqref{NMiter} using the finite
element method. The coding with FreeFem++ resembles very much the underline
mathematics of the problem. This package includes high level constructs to
define domains, meshes, finite element spaces, and variational forms.

\begin{figure}
\begin{center}
\scalebox{1.0}{\includegraphics[width=1.0\textwidth]{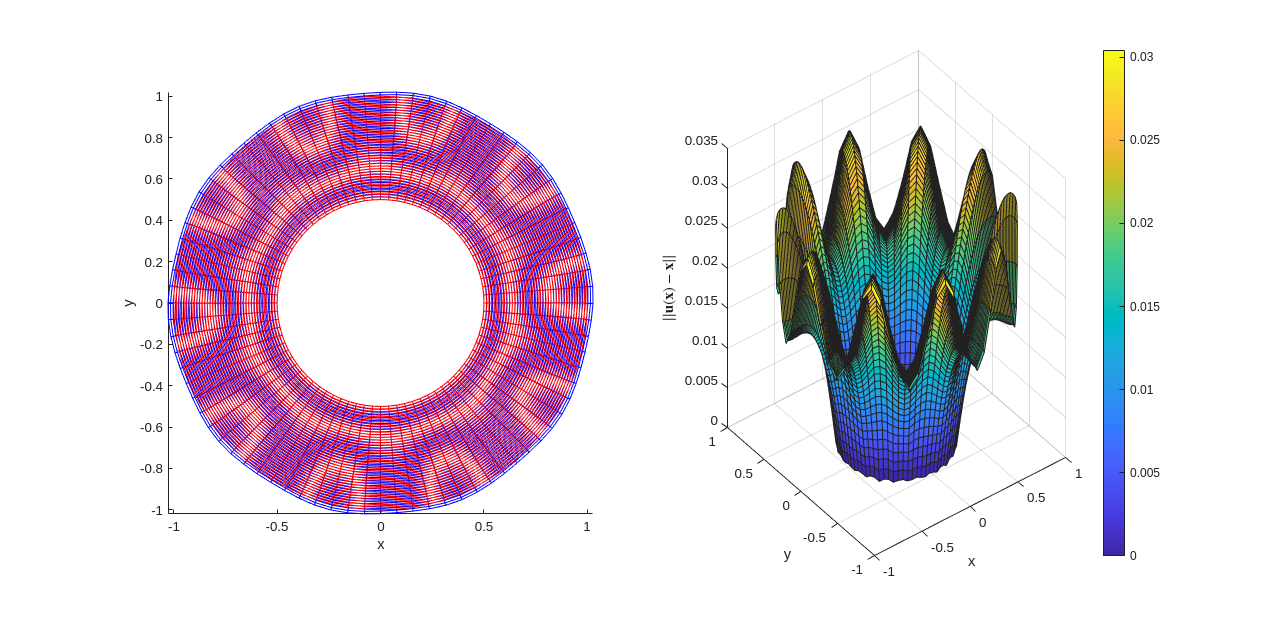}}
\caption{On the left, deformed configuration (blue) superimposed
onto the reference configuration (red). On the right, surface plot
showing the norm of the displacement vector
$\ts{u}(\ts{x})-\ts{x}$.}\label{fig:3}
\end{center}
\end{figure}

\begin{figure}
\begin{center}
\scalebox{1.0}{\includegraphics[width=1.0\textwidth]{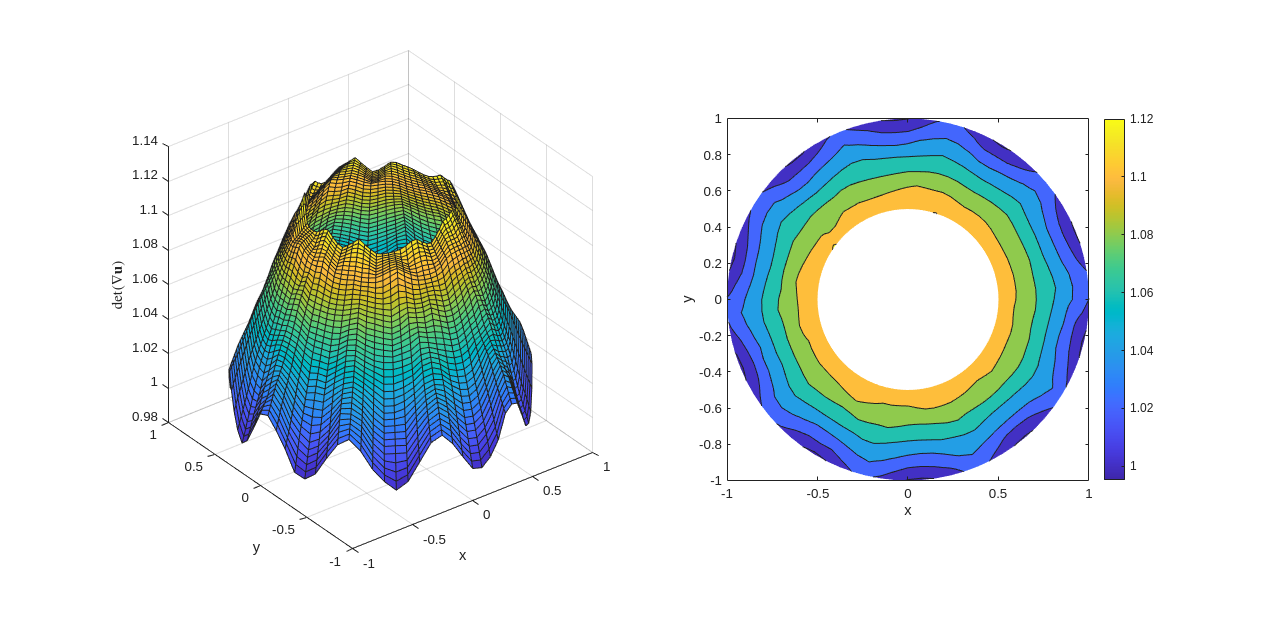}}
\caption{On the left a surface plot of the determinant of the
deformation gradient $\nabla\ts{u}$, with is corresponding
contour plot on the right.}\label{fig:4}
\end{center}
\end{figure}

Using this method we computed an approximate local minimizer for \eqref{functC}
for the data \eqref{num_data} with $c_1=0$ and for $\omega=1.6$. (When $c_1=0$,
the $\omega^*$ where the complementing condition fails is roughly the same as
the one in Table \ref{tab_1} for $p=4$.) In Newton's method we took $\ts{u}_0$
to be the reference configuration and the parameter $\mbox{TOL}=10^{-6}$. The
figures we show now where done using MATLAB\texttrademark~after interpolating
the FreeFem++ finite element computed solution onto a uniform mesh. In Figure
\ref{fig:3} we show on the left a superposition of the reference configuration
(red) onto the deformed approximate solution. We can see a pattern with 10
bumps near the outer boundary with further patterns in the interior. On the
right of Figure \ref{fig:3} we show a plot of the norm of corresponding
displacement vector $\ts{u}(\ts{x})-\ts{x}$. Figure \ref{fig:4} shows the
determinant of the deformation gradient of the computed approximation
$\nabla\ts{u}$, with is corresponding contour plot (right panel).

\section{Final comments}
The computation of $\omega_*$ and $\ts{h}_*$ in Theorem \ref{GBT} such that 
$L(\omega_*)[\ts{h}_*]=\ts{0}$, with $L(\cdot)$ given by \eqref{Linop}, is an 
example of what is called a \textit{nonlinear eigenvalue problem}. For some of 
the theory and methods for the solution of these type of problems we refer to
\cite{MeVo2004} and \cite{Vo2014} and the references there in. However our 
problem is not amenable to these type of approaches for two reasons:
\begin{enumerate}
 \item 
 The trivial solution $\ts{u}_\omega$ is not known explicitly and in
general, is not a uniform expansion. Thus the specific dependence of $L(\cdot)$
in $\omega$ is unknown and it is not a constant coefficient operator. Thus for
instance, derivatives of $L(\cdot)$ with respect to respect to $\omega$ are 
either to complicated or out of the question.
\item
After discretization of $L(\omega_*)[\ts{h}_*]=\ts{0}$ via finite element 
methods, the resulting matrix has dimensions in the several thousands each,
thus making the evaluations of $L(\cdot)$ very time consuming tasks.
\end{enumerate}
The methods proposed in \cite{OoMiSoYaZh2017} address these two issues. The 
idea is that for any given $\omega$, one considers the \textit{linear 
eigenvalue problem}
\[
 L(\omega)[\ts{h}]=\lambda\ts{h},\quad\ts{h}\ne\ts{0}.
\]
The eigenvalues $\lambda$, called \textit{linear eigenvalues}, are now
functions of $\omega$ and thus one can
numerically compute values of $\omega$ for which $\lambda(\omega)=0$. The 
values of $\omega$ can be updated numerically using a secant type iteration 
which does not require derivatives of $L(\cdot)$ with respect to $\omega$. The
linear eigenvalues of these problems can be computed with subroutines such as
ARPACK which allows for the computation of just a few small eigenvalues with
corresponding eigenfunctions. However, there is an extra complication to our
problem, which is that the nonlinear eigenvalues are expected to accumulate at a
point where the complementing condition fails, thus making computing these
eigenvalues using root finding methods a daunting numerical task.

\appendix
\section{Appendix}\label{appd}
\begin{lem}
Let $\Omega$ be given by \eqref{body} and $\ts{v},\ts{u}\in C^2(\bar{\Omega})$.
Then
 \[
 \int_{\Omega}(\nabla\ts{u})\ts{t}\cdot(\nabla\ts{v})\ts{t}\,\dif\ts{x}=
 -\int_{\Omega}\ts{v}(\ts{x})\cdot(\nabla((\nabla\ts{u})\ts{t})\ts{t})
\,\dif\ts{x},
\]
where $\ts{t}=(-y,x)$.
\end{lem}
\begin{prueba}
 Using that $(\nabla\ts{u})\ts{t}=-y\ts{u}_x+x\ts{u}_y$, we get that
 \[
\ts{v}\cdot[\nabla((\nabla\ts{u})\ts{t})\ts{t}]=
-y\ts{v}\cdot\left(-y\ts{u}_x+x\ts{u}_y\right)_x+
  x\ts{v}\cdot\left(-y\ts{u}_x+x\ts{u}_y\right)_y.
 \]
Using the identity
\[
 \int_{\Omega}\ts{v}\cdot\ts{w}_{x_k}\,\dif\ts{x}=
 \int_{\partial\Omega}(\ts{w}\cdot\ts{v})(\ts{n}\cdot\ts{e}_k)\,\dif s(\ts{x})
 -\int_{\Omega}\ts{w}\cdot\ts{v}_{x_k}\,\dif\ts{x},\quad k=1,2,
\]
where $\ts{n}$ is the unit normal to $\partial\Omega$, $\ts{e}_1=\ts{\imath}$,
and $\ts{e}_2=\ts{\jmath}$. Now
\begin{eqnarray*}
 \int_{\Omega}\ts{v}(\ts{x})\cdot(\nabla((\nabla\ts{u})\ts{t})\ts{t})
\,\dif\ts{x}&=&\int_{\Omega}\left[-y\ts{v}\cdot\left(-y\ts{u}_x
+x\ts{u}_y\right)_x+x\ts{v}\cdot\left(-y\ts{u}_x+x\ts{u}_y\right)_y\right]\,
\dif\ts{x},\\
&=&\int_{\partial\Omega}(-y\ts{v}\cdot(-y\ts{u}_x+x\ts{u}_y))(\ts{n}
\cdot\ts{\imath})\,\dif s(\ts{x})\\
&&-\int_{\Omega}(-y\ts{u}_x+x\ts{u}_y)
\cdot(-y\ts{v})_x\,\dif\ts{x}\\
&&+\int_{\partial\Omega}(x\ts{v}\cdot(-y\ts{u}_x+x\ts{u}_y))(\ts{n}
\cdot\ts{\jmath})\,\dif s(\ts{x})\\
&&-\int_{\Omega}(-y\ts{u}_x+x\ts{u}_y)
\cdot(x\ts{v})_y\,\dif\ts{x},\\
&=&-\int_{\Omega}(-y\ts{u}_x+x\ts{u}_y)
\cdot(-y\ts{v}_x+x\ts{v}_y)\,\dif\ts{x},\\
&=&-\int_{\Omega}(\nabla\ts{u})\ts{t}\cdot(\nabla\ts{v})\ts{t}\,\dif\ts{x},
\end{eqnarray*}
where we used that since $\ts{n}=(x,y)$, the integrals over the boundary
cancel.
\end{prueba}
Setting $\ts{t}=(-y,x)$, we have the functional
\[ 
I(\ts{u},\tsg{\nu})=\int_{\Omega}\left[W(\nabla\ts{u}(\ts{x}))
+\frac{1}{2}\rho_0\,\tsg{\nu}\cdot\tsg{\nu}
-\rho_0\omega\,\tsg{\nu}\cdot(\nabla\ts{u})\ts{t}
\right]\,\dif\ts{x}.
\]
The first variation of this (Hamiltonian) functional for variations 
$(\ts{v},\tsg{\eta})$ of $(\ts{u},\tsg{\nu})$ vanishing on $\Gamma_d$, is given 
by
\begin{eqnarray*}
\delta I(\ts{u},\tsg{\nu})[\ts{v},\tsg{\eta}]
&=&\left.\td{}{\eps}I(\ts{u}+\eps\ts{v},
\tsg{\nu}+\eps\tsg{\eta})\right|_{\eps=0},\\
&=&\int_{\Omega}\left[\ts{S}(\nabla\ts{u}(\ts{x})):\nabla\ts{v}+
+\rho_0\,\tsg{\nu}\cdot\tsg{\eta}
-\rho_0\omega\,\tsg{\eta}\cdot(\nabla\ts{u})\ts{t}
-\rho_0\omega\,\tsg{\nu}\cdot(\nabla\ts{v})\ts{t}
\right]\,\dif\ts{x},\\
&=&\int_{\Omega}\left[\ts{S}(\nabla\ts{u}(\ts{x})):\nabla\ts{v}+
+\rho_0\,\tsg{\nu}\cdot\tsg{\eta}
-\rho_0\omega\,\tsg{\eta}\cdot(\nabla\ts{u})\ts{t}
+\rho_0\omega\,\ts{v}\cdot(\nabla\tsg{\nu})\ts{t}
\right]\,\dif\ts{x},\\
&=&\int_{\Omega}\left[\left(-\Div\ts{S}(\nabla\ts{u}(\ts{x}))
+\rho_0\omega\,(\nabla\tsg{\nu})\ts{t}\right)\cdot\ts{v}
+\rho_0\left(\tsg{\nu}
-\omega\,(\nabla\ts{u})\ts{t}\right)\cdot\tsg{\eta}\right]
\,\dif\ts{x}\\&&+
\int_{\Gamma_f}
[\ts{S}(\nabla\ts{u}(\ts{x}))\ts{n}]\cdot\ts{v}(\ts{x})
\,\dif s.
\end{eqnarray*}
Formally Hamilton's equations are given by
\begin{eqnarray*}
 -\Div\ts{S}(\nabla\ts{u}(\ts{x}))
+\rho_0\omega\,(\nabla\tsg{\nu})\ts{t}&=&\ts{0},\\
\rho_0\left(\tsg{\nu}
-\omega\,(\nabla\ts{u})\ts{t}\right)&=&\ts{0},
\end{eqnarray*}
together with the traction free boundary condition 
$\left.\ts{S}(\nabla\ts{u}(\ts{x}))\ts{n}\right|_{\Gamma_f}=\ts{0}$.

The second variation of $I$ for variations 
$(\ts{w},\tsg{\gamma})$ of $(\ts{u},\tsg{\nu})$ vanishing on $\Gamma_d$, is 
given by
\begin{eqnarray*}
(\delta^2I(\ts{u},\tsg{\nu})[\ts{v},\tsg{\eta}])[\ts{w},\tsg{\gamma}]
&=&\left.\td{}{\eps}\,\delta I(\ts{u}+\eps\ts{w},
\tsg{\nu}+\eps\tsg{\gamma})[\ts{v},\tsg{\eta}]\right|_{\eps=0},\\
&=&\int_{\Omega}\big[\nabla\ts{w}:\ts{\mc{A}}(\nabla\ts{u})
[\nabla\ts{v}]+\rho_0\,\tsg{\gamma}\cdot\tsg{\eta}\\
&&-\rho_0\omega\,\tsg{\eta}\cdot(\nabla\ts{w})\ts{t}
-\rho_0\omega\,\tsg{\gamma}\cdot(\nabla\ts{v})\ts{t}
\big]\,\dif\ts{x},\\
&=&\int_{\Omega}\big[\nabla\ts{w}:\ts{\mc{A}}(\nabla\ts{u})
[\nabla\ts{v}]+\rho_0\,\tsg{\gamma}\cdot(\tsg{\eta}
-\omega\,(\nabla\ts{v})\ts{t})\\&&
-\rho_0\omega\,\tsg{\eta}\cdot(\nabla\ts{w})\ts{t}
\big]\,\dif\ts{x}.
\end{eqnarray*}
When set to zero this second variation gives the weak form of the linearised 
problem
\begin{eqnarray*}
 -\Div\ts{\mc{A}}(\nabla\ts{u})
[\nabla\ts{v}]
+\rho_0\omega\,(\nabla\tsg{\eta})\ts{t}&=&\ts{0},\\
\rho_0\left(\tsg{\eta}
-\omega\,(\nabla\ts{v})\ts{t}\right)&=&\ts{0},
\end{eqnarray*}
together with the linearized traction free boundary condition 
$\left.\ts{\mc{A}}(\nabla\ts{u})
[\nabla\ts{v}]\ts{n}\right|_{\Gamma_f}=\ts{0}$.

\end{document}